\documentclass[11pt,a4paper]{article}
\usepackage[T1]{fontenc}
\usepackage[utf8]{inputenc}
\usepackage{lmodern}
\usepackage[margin=26mm]{geometry}
\usepackage{amsmath,amssymb,amsthm}
\usepackage{booktabs,array,enumitem}
\usepackage[colorlinks=true,linkcolor=black,citecolor=black,urlcolor=black]{hyperref}

\newtheorem{theorem}{Theorem}
\newtheorem{lemma}[theorem]{Lemma}
\newtheorem{corollary}[theorem]{Corollary}
\newtheorem{proposition}[theorem]{Proposition}
\theoremstyle{remark}
\newtheorem{remark}[theorem]{Remark}

\newcommand{\R}{\mathbb{R}}
\newcommand{\C}{\mathbb{C}}
\newcommand{\Hoo}{H^{1,1}}
\newcommand{\cS}{\mathcal{S}}
\newcommand{\Go}{G_o}
\newcommand{\Gob}{\overline{G_o}}
\newcommand{\abs}[1]{\lvert#1\rvert}
\newcommand{\norm}[1]{\lVert#1\rVert}
\newcommand{\bignorm}[1]{\Bigl\lVert#1\Bigr\rVert}
\newcommand{\eps}{\epsilon}
\newcommand{\one}{\mathbf{1}}
\newcommand{\sv}{\mathsf{v}}
\newcommand{\sw}{\mathsf{w}}
\newcommand{\dd}{\,d}
\DeclareMathOperator{\re}{Re}
\DeclareMathOperator{\im}{Im}
\DeclareMathOperator{\supp}{supp}
\DeclareMathOperator{\diag}{diag}
\newcommand{\step}[1]{\par\smallskip\noindent\emph{#1}\enspace}
\newenvironment{inwords}{\begin{quote}\textbf{In plain English.}}{\end{quote}}

\title{Defocusing NLS on the half-line with decaying Dirichlet data:\\
closeness to a full-line solution}
\begin{document}
\author{D.~C. Antonopoulou$^{\$}$, A. Chatziafratis$^{**}$, S. Kamvissis$^{*}$}
\date{ }


\maketitle

\thanks{$^*$ Mathematics Building, University of Crete, GR--700 13
Heraklion, Greece, and, Institute of Applied and Computational
Mathematics, FORTH, GR--711 10 Heraklion, Greece, email:
spyros@tem.uoc.gr}

\thanks{$^\$$ Department of Mathematics, University
of Athens, Greece, email: danton@math.uoa.gr}

\thanks{$^{**}$ Waseda Research Institute for Science and Engineering, Waseda University, Tokyo, Japan, email: chatziafrati@math.uoa.gr}

\begin{abstract}
We study the defocusing cubic nonlinear Schr\"odinger equation on the half-line $x>0$, starting from rest and driven by a prescribed value $u(0,t)=g_0(t)$ at the ``wall'' $x=0$. If $g_0$ decays, the wall eventually stops acting, and one expects the solution to behave like a solution on the whole line. We prove this for data of any size. The solution is uniformly close to an odd full-line solution: exponentially close for exponentially decaying data (Theorem~\ref{thm:exp}), and $O(t^{-N})$-close for every $N$ for Schwartz data (Theorem~\ref{thm:alg}). The global uniform Deift--Zhou long-time asymptotics follow. The key point is a bound, uniform in time, on the scattering coefficient $a_t(k)$ for real $k$. For exponentially decaying data it follows from a direct estimate on the axis. For Schwartz data that estimate is not enough, and we obtain the bound by estimating $a_t$ slightly above the real axis, where the influence of the wall is easy to control, and then returning to the axis ``at no cost''.
\end{abstract}

\tableofcontents

\section{Introduction}
\subsection{The problem}
The equation is
\begin{equation}\label{eq:nls}
iu_t+u_{xx}-2\abs{u}^2u=0\ (x,t>0),\qquad u(x,0)=0,\qquad u(0,t)=g_0(t).
\end{equation}
Here $u(x,t)$ is complex-valued. It describes, for example, the envelope of a wave packet in a weakly nonlinear medium. The minus sign makes the nonlinearity \emph{defocusing}: it pushes the wave apart, and there are no solitary waves that decay at infinity. The medium starts at rest, $u(x,0)=0$, and all the energy enters through the ``wall'' $x=0$, where the value of $u$ is prescribed.

Throughout, $g_0\in C^\infty([0,\infty))$ vanishes to all orders at $t=0$, so that it matches the zero initial state smoothly. We measure its decay by
\[
\Gamma(t)=\abs{g_0(t)}+\abs{g_0'(t)}+\abs{g_0''(t)}.
\]
A function is \emph{Schwartz} if it and all its derivatives decay faster than every power of $t$.

\paragraph{The question.} When $g_0$ has almost died out, the wall just holds $u$ at nearly zero. A solution that vanishes at $x=0$ extends to an \emph{odd} function on the whole line, $u(-x,t)=-u(x,t)$, and the extension solves the same equation without any wall. So for large $t$ we expect $u$ to be close to some odd full-line solution $U$. Is this true for large data, and how close are they?

This matters because the equation on the full line is \emph{completely integrable}: a nonlinear version of the Fourier transform solves it, and its long-time behaviour is known in detail \cite{DZ93,DZ03}. If $u$ is close enough to $U$, that knowledge carries over to the half-line.

\subsection{Results}
We write $\Hoo$ for the space of functions $f$ on $\R$ with $f,f',xf\in L^2(\R)$: one derivative and one power of spatial decay, both measured in mean square. $\Phi_t$ is the full-line defocusing flow on $\Hoo$ \cite{DZ03}; it takes initial data to the solution at time $t$. $\cS:q\mapsto r$ is the scattering map, the nonlinear Fourier transform explained in Section~\ref{sec:nft}. It is a bijection from $\Hoo$ onto $\{r\in\Hoo:\sup\abs{r}<1\}$, continuous both ways \cite{Zhou98,DZ03}. For $\gamma>0$, $\mathcal D_\gamma$ is the set of $g_0$ as above with $|||g_0|||_\gamma=\sum_{j\le3}\sup_t e^{\gamma t}\abs{g_0^{(j)}(t)}<\infty$.

\begin{theorem}[Exponentially decaying data]\label{thm:exp}
Let $\gamma>0$ and $g_0\in\mathcal D_\gamma$. There is $\rho_\infty\in\Hoo$, $\sup\abs{\rho_\infty}<1$, such that with $U(t)=\Phi_t(\cS^{-1}\rho_\infty)$ (full-line defocusing solution, odd in $x$),
\[
\sup_{x\ge0}\abs{u(x,t)-U(x,t)}\le Ce^{-\gamma't}\qquad(\gamma'<\gamma).
\]
Consequently the Deift--Zhou asymptotics of $\rho_\infty$ hold on $x\ge\varepsilon t$ with error $O(t^{-1/2-\kappa})$, $\kappa<\frac14$; the coefficients depend continuously on $g_0$; $g_0\mapsto\rho_\infty$ is a continuous mapping from $\mathcal D_\gamma$ to $\Hoo$. No hypothesis on the Neumann trace $u_x(0,t)$ is used.
\end{theorem}

\begin{theorem}[Algebraically decaying and Schwartz data]\label{thm:alg}
Suppose $\Gamma(t)=O(t^{-\alpha})$ with $\alpha>7$ (in particular, $g_0$ Schwartz). There is $\rho_\infty\in\Hoo$ with $\sup\abs{\rho_\infty}<1$ such that $U(t)=\Phi_t(\cS^{-1}\rho_\infty)$ is odd in $x$ and satisfies
\[
\sup_{x\ge0}\abs{u(x,t)-U(x,t)}\le C\Bigl(\Gamma(t)+\int_t^\infty(1+s)^6\Gamma(s)\dd s\Bigr).
\]
For Schwartz $g_0$ the right side is $O(t^{-N})$ for every $N$. No smallness is assumed.
\end{theorem}

\begin{corollary}\label{cor:dz}
If $\alpha>15/2$, then $\norm{u(t)}_{L^\infty}=O(t^{-1/2})$, and the Deift--Zhou asymptotics of $U$ \textup{\cite[Theorem 1.1]{DZ03}} hold for $u$ uniformly in $x\ge0$, with error $O(t^{-1/2-\kappa})$ for every $\kappa<\min(\frac14,\alpha-\frac{15}2)$.
\end{corollary}

Some comments on these statements.
\begin{itemize}
\item \emph{What the asymptotics say.} For large $t$,
\begin{equation}\label{eq:dz}
u(x,t)=t^{-1/2}\,\alpha_\infty(k_0)\,e^{ix^2/4t-i\nu(k_0)\log t}+O(t^{-1/2-\kappa}),\qquad k_0=-\frac{x}{4t},
\end{equation}
\[
\nu(k)=-\frac1{2\pi}\log\bigl(1-\abs{\rho_\infty(k)}^2\bigr),\qquad\abs{\alpha_\infty(k)}^2=\tfrac12\nu(k).
\]
Each frequency travels at its own constant speed, so at time $t$ the point $x$ sees the frequency $k_0$. The amplitude decays like $t^{-1/2}$, as in the linear equation. The nonlinearity leaves its mark in $\nu$, including a slow logarithmic drift of the phase. The formula for the phase of $\alpha_\infty$ is given in \cite{DZ03}, where the drift is written with $\log 2t$; the difference is the constant phase $\nu\log2$, which we include in $\alpha_\infty$.
\item \emph{The leading term vanishes at the wall.} Since $U$ is odd, $\rho_\infty(0)=0$, so $\nu(k_0)\to0$ as $x/t\to0$.
\item \emph{Closeness is as good as the data allow.} $U(0,t)=0$, so $\sup_{x\ge0}\abs{u-U}\ge\abs{g_0(t)}$ always. For data that do not decay exponentially, exponential closeness to an odd solution is therefore impossible.
\item \emph{The exponents are not optimised.} The loss of six powers of $t$ comes from our estimates.
\item \emph{The region.} In Theorem~\ref{thm:exp}, too, $x\ge\varepsilon t$ can be replaced by $x\ge0$, by Corollary~\ref{cor:dz}.
\end{itemize}

\subsection{Relation to earlier work}\label{sec:earlier}
Boundary value problems for integrable equations are sometimes studied by the so-called \emph{unified transform} of Fokas \cite{Fokas97}, developed for the present equation by Fokas, Its and Sung \cite{FIS05}. This method however needs two boundary values, $u(0,t)$ and $u_x(0,t)$, although only one can be prescribed. This raises the necessity of a rigorous study of a Dirichlet-to-Neumann map. For times up to any finite $T$ this was indeed provided by \cite{FIS05}.

For the long time behavior of the Dirichlet problem one must accordingly control the long time behavior of the unknown \emph{Neumann trace} $u_x(0,t)$.
Antonopoulou and Kamvissis \cite{AK15} did this for the problem \eqref{eq:nls} itself. For zero initial data, the defocusing sign and decaying Dirichlet data, they prove that $u_x(0,\cdot)$ is square-integrable in time and that it decays pointwise. Fast enough pointwise decay opens a Riemann--Hilbert route to the long-time behaviour. The addendum in \cite{AK15} treats non-zero initial data.

Here we take a different route. We never transform in the time variable. Instead we extend $u$ to an odd function on the line, treat the wall as a localised force, and follow the ordinary full-line scattering data as that force acts. The only information on $u_x(0,t)$ that enters is that it is square-integrable in time. This is already in \cite{AK15}; Lemma~\ref{lem:apriori} gives a short proof from conservation laws, to keep the paper self-contained and to record how the constants depend on $g_0$. So the control of the Neumann trace is not new by itself. What we add is the comparison with an odd full-line solution, with a rate that is governed by the decay of $g_0$ and is uniform up to the wall $x=0$, and the uniform bound on $a_t$ behind it.

As far as we know, nobody has ever conducted a rigorous unconditional long-time IBVP asymptotic analysis for  equations other than defocusing NLS.\footnote{or even defocusing NLS until now!}  We are confident that our new idea will apply to several nonlinear equations that admit a Lax pair representation and several boundary problems. Some related research is already underway.

\subsection{The viewpoint of integrability}
On the full line the defocusing NLS equation is integrable. In spectral terms this means the following. To the solution at time $t$ one associates scattering data for the first Lax operator, a Dirac operator: a coefficient $a_t(k)$, the inverse of the transmission coefficient, and a reflection coefficient $r_t(k)$, where $k$ is the spectral variable of the nonlinear Fourier transform (Section~\ref{sec:nft}). In the defocusing case there are no eigenvalues. Under the full-line flow $a$ does not change, $a_t(k)=a_0(k)$, and $r_t$ only acquires an explicit phase. The conservation of $a(k)$ for every $k$ is the spectral form of the infinitely many conserved integrals.

The half-line problem \eqref{eq:nls} is, strictly speaking, not integrable, because the Dirichlet data are not zero. The simple law $a_t=a_0$ is lost. In its place there are evolution equations for $a_t$ and $r_t$ that involve the solution itself, through its Jost solutions. They do not form a closed system and cannot be solved explicitly, but they can be estimated. Since the forcing decays, the scattering data change less and less, and we show that they converge.

Two estimates are needed. The first is the uniform bound \eqref{eq:goal} on $a_t$. It keeps the limit inside the class of defocusing NLS solutions: the reflection coefficient of such a solution has modulus strictly less than $1$, and $\abs{r_t}$ stays away from $1$ exactly when $\abs{a_t}$ stays bounded. If \eqref{eq:goal} failed, the limit of the scattering data would not necessarily be the scattering data of any solution. The direct estimate \eqref{eq:directidea} gives \eqref{eq:goal} for exponentially decaying Dirichlet data; the general case is more intricate (Section~\ref{sec:uniform}). The second estimate is a rate of convergence for the reflection coefficient with its phase removed (Proposition~\ref{prop:conv}).

The limit $\rho_\infty$ defines a new full-line solution $U$ of defocusing NLS (Remark~\ref{rem:linearizable}). By construction $U$ is odd, so it vanishes at $x=0$: it solves the linearizable problem. Finally, to compare $u$ and $U$ in physical space, we return from the scattering data by inverse scattering in the form of Riemann--Hilbert factorization problems (Section~\ref{sec:proofs}).

\subsection{How to read this paper}
Section~\ref{sec:idea} explains the whole argument without proofs, beginning with the linear equation, where everything is explicit. Sections~\ref{sec:reduction}--\ref{sec:proofs} contain the proofs; most results are followed by a short plain-language summary. Appendix~\ref{app:notation} collects the notation, and Appendix~\ref{app:facts} the standard facts that we use. The letter $C$ denotes a constant that may change from line to line. It depends on $g_0$ but never on $x$, $t$ or $k$.

\section{The idea of the proof}\label{sec:idea}
\subsection{A linear model}
Drop the nonlinear term: $iu_t+u_{xx}=0$ for $x>0$, with $u(x,0)=0$ and $u(0,t)=g_0(t)$. The natural tool on a half-line is the sine transform $\hat u(\xi,t)=\int_0^\infty u(x,t)\sin(\xi x)\dd x$. Two integrations by parts give
\[
\hat u_t=-i\xi^2\hat u+i\xi g_0(t),\qquad\text{so}\qquad e^{i\xi^2t}\hat u(\xi,t)=i\xi\int_0^te^{i\xi^2s}g_0(s)\dd s.
\]
The left side is the ``profile'': the transform with its free oscillation removed. If the wall stopped acting, the profile would stop changing. Since $g_0$ decays, the profile converges as $t\to\infty$, and its limit is the profile of a solution $U$ with $U(0,t)=0$. The error is the part of the integral that has not yet happened:
\[
\hat u-\hat U=-i\xi\int_t^\infty e^{i\xi^2(s-t)}g_0(s)\dd s.
\]
Transforming back gives $u-U=-\int_t^\infty E(x,s-t)\,g_0'(s)\dd s$, where $E$ is a complementary error function on a ray $\arg z=\pm\pi/4$ and is bounded. Hence
\[
\sup_{x\ge0}\abs{u(x,t)-U(x,t)}\le C\int_t^\infty\abs{g_0'(s)}\dd s.
\]

This is the pattern we follow for the nonlinear equation: \emph{find the quantity that is constant when the wall is ``silent'', show that the wall changes it by an integrable amount, and compare with its limit.}

\subsection{The nonlinear Fourier transform}\label{sec:nft}
On the full line, the defocusing equation has a transform that plays the role of the Fourier transform. Given a function $q(x)$ (the solution at one fixed time), one studies the linear system
\begin{equation}\label{eq:lax}
\psi_x=\begin{pmatrix}-ik&q\\\bar q&ik\end{pmatrix}\psi,\qquad k\in\R.
\end{equation}
Think of $q$ as an obstacle and $\psi$ as an incoming wave of frequency $k$. A pure wave $(1,0)^Te^{-ikx}$ comes in from the left. After passing the obstacle it emerges as a combination
\[
a(k)\begin{pmatrix}1\\0\end{pmatrix}e^{-ikx}+b(k)\begin{pmatrix}0\\1\end{pmatrix}e^{ikx},\qquad\text{with}\qquad\abs{a(k)}^2=1+\abs{b(k)}^2.
\]
The \emph{reflection coefficient} is $r=b/a$. It satisfies
\begin{equation}\label{eq:ra}
1-\abs{r}^2=\abs{a}^{-2},
\end{equation}
so $\abs{r}<1$ always. If $q$ evolves by the defocusing equation, then $a$ does not change at all, and $r$ only rotates: $r(k,t)=e^{4ik^2t}r(k,0)$. The function $q$ can be recovered from $r$ by solving a \emph{Riemann--Hilbert problem}, a linear problem in the complex $k$-plane. The analogy is summarised in Table~\ref{tab:analogy}.

\begin{table}[t]
\centering
\caption{The linear problem and its nonlinear counterpart.}\label{tab:analogy}
\begin{tabular}{@{}>{\raggedright\arraybackslash}p{0.44\textwidth}>{\raggedright\arraybackslash}p{0.48\textwidth}@{}}
\toprule
Linear equation & Defocusing NLS\\\midrule
sine transform $\hat u(\xi,t)$ & reflection coefficient $r_t(k)$ of the odd extension\\
free oscillation $e^{-i\xi^2t}$ & free oscillation $e^{4ik^2t}$\\
profile $e^{i\xi^2t}\hat u$ & profile $\rho_t=e^{-4ik^2t}r_t$\\
forcing changes the profile by $i\xi e^{i\xi^2t}g_0$ & forcing changes $\rho_t$ by \eqref{eq:F}, which involves the solution itself\\
inverse sine transform & Riemann--Hilbert problem\\
inverse always bounded & inverse bounded only if $\sup\abs{r_t}\le1-\varepsilon_0$\\\bottomrule
\end{tabular}
\end{table}

\subsection{The difficulty}
The last line of the table is where the nonlinear problem is genuinely harder. By \eqref{eq:ra}, $\abs{r_t}$ stays away from $1$ exactly when $\abs{a_t}$ stays bounded, so we need
\begin{equation}\label{eq:goal}
\sup_{t\ge0}\ \sup_{k\in\R}\abs{a_t(k)}<\infty.
\end{equation}
Without the wall, $a_t$ would be constant. With the wall, it changes at a rate proportional to $\Gamma(t)$, but the constant of proportionality can be large. The only direct estimate for real $k$ is exponential in $\norm{V(t)}_{L^1}$, where $V$ is the odd extension. A dispersing wave spreads over a region of length about $t$ while its $L^2$ norm stays bounded, so $\norm{V(t)}_{L^1}$ may grow like $t^{1/2}$. The direct estimate therefore gives only
\begin{equation}\label{eq:directidea}
\bigl|\partial_t\log\abs{a_t(k)}\bigr|\le Ce^{C\sqrt{1+t}}\,\Gamma(t).
\end{equation}
This is proved in Lemma~\ref{lem:direct}. Exponential decay of $g_0$ beats the factor $e^{C\sqrt{1+t}}$: the right side of \eqref{eq:directidea} is then integrable in time, and since $a_0\equiv1$, \eqref{eq:goal} follows at once (Corollary~\ref{cor:direct}). So for exponentially decaying data the direct estimate is all that is needed here. Schwartz decay need not beat that factor: $g_0(t)\sim e^{-t^{1/4}}$ is an example.

\subsection{The way around it}
For data that decay more slowly than $e^{-C\sqrt t}$ we need another argument. The function $a_t(k)$ extends analytically to the upper half-plane $\im k>0$, and there the situation is much better.
\begin{enumerate}
\item \emph{Leave the axis.} At height $\im k=\kappa>0$ the incoming waves are damped, and the wall changes $\log a_t$ at a rate of at most $C\Gamma(t)/\kappa$ (Lemma~\ref{lem:offaxis}). There is no exponential, only the factor $1/\kappa$.
\item \emph{Come back.} Could $\abs{a_t}$ have a tall, very narrow spike on the axis that is invisible at height $\kappa$? No: a narrow spike in $k$ requires $V$ to extend very far in $x$, just as in Fourier analysis. We know that the solution essentially lives in $\abs{x}\le R$ with $R$ a power of $t$, so a localized spike in $k$ has width at least about $1/R$. If $\kappa$ is chosen smaller than $1/R$, the maximum on the axis is seen, almost undiminished, at height $\kappa$ (Lemma~\ref{lem:spikes}).
\item \emph{Balance.} Here $\kappa$ is a power of $1/t$, so the cost $1/\kappa$ is only a power of $t$, which Schwartz decay absorbs. Going from time $T$ to $2T$ multiplies the bound by $1+O(T^{-\eps})$. Doubling the time over and over gives a convergent product, and \eqref{eq:goal} follows (Proposition~\ref{prop:uniform}).
\end{enumerate}
Once \eqref{eq:goal} is known, everything else costs only powers of $t$, and the plan of the linear model goes through:
\begin{description}[leftmargin=5.2em,style=sameline,font=\normalfont,itemsep=1pt]
\item[Section~\ref{sec:reduction}] Subtract a correction near the wall and extend oddly. The wall becomes a force $\Go$ supported in $\abs{x}\le1$, of size $\Gamma(t)$.
\item[Section~\ref{sec:scattering}] Set up the scattering data, and show that they can be differentiated in time.
\item[Section~\ref{sec:uniform}] Prove \eqref{eq:directidea}, which settles exponentially decaying data. Then prove \eqref{eq:goal} in general by the three steps above.
\item[Section~\ref{sec:convergence}] Show that $\norm{\partial_t\rho_t}\le C(1+t)^6\Gamma(t)$, so $\rho_t\to\rho_\infty$.
\item[Section~\ref{sec:proofs}] Let $U$ be the full-line solution with limiting profile for the reflection coefficient $\rho_\infty$. Compare it with $u$ through their Riemann--Hilbert problems.
\end{description}

\section{Reduction to a forced full-line problem}\label{sec:reduction}
An odd extension of $u$ itself would jump at $x=0$, because $u(0,t)=g_0(t)\ne0$. We first subtract an explicit function that carries the boundary value. It has two terms: the first makes the remainder vanish at $x=0$, and the second makes the remaining force vanish there too.

Fix a cutoff $\phi\in C^\infty([0,\infty))$ with $\phi=1$ on $[0,\frac12]$ and $\phi=0$ on $[1,\infty)$, and put
\[
c(t)=-ig_0'(t)+2\abs{g_0(t)}^2g_0(t),\qquad w(x,t)=g_0(t)\,\phi(x)+\frac12\,c(t)\,x^2\phi(x),\qquad v=u-w.
\]
For $0\le x\le\frac12$ we have $\phi=1$, so $w=g_0+\frac12cx^2$ there, and hence $w(0,t)=g_0(t)$, $w_t(0,t)=g_0'(t)$ and $w_{xx}(0,t)=c(t)$. By the equation at $x=0$, $c(t)=u_{xx}(0,t)$. Then $v(0,t)=0$ and $iv_t+v_{xx}-2\abs{v}^2v=G$ with
\begin{equation}\label{eq:G}
G=-iw_t-w_{xx}+2\bigl(\abs{v+w}^2(v+w)-\abs{v}^2v\bigr),\qquad G(0,t)=\underbrace{-ig_0'}_{-iw_t}\underbrace{{}-c}_{-w_{xx}}+2\abs{g_0}^2g_0=0.
\end{equation}
Let $V,\Go$ be the odd extensions of $v,G$ to $\R$. As $v$ and $G$ vanish at $x=0$, their odd extensions are continuous and lie in $H^1$. The function $V_x$ is even and continuous, so $V_{xx}$ contains no point mass at $0$. Hence
\begin{equation}\label{eq:forced}
iV_t+V_{xx}-2\abs{V}^2V=\Go\ \text{ on }\R,\qquad V(\cdot,0)=0,\qquad\supp\Go\subset[-1,1].
\end{equation}
\begin{inwords}
The wall has been replaced by an external force $\Go$ that acts only on $\abs{x}\le1$. Outside a small, fast-decaying correction $w$, the half-line solution $u$ is the right half of $V$.
\end{inwords}

\begin{lemma}[Well-posedness]\label{lem:wp}
\eqref{eq:forced} has a unique global solution $V\in C([0,\infty);\Hoo)$, odd in $x$. It lies in $C([0,\infty);H^2)$ and has $V_t\in C([0,\infty);H^1)$. For each $T$, $V(T)\in\Hoo$ depends continuously on $g_0$ in the $C^3([0,T])$ norm.
\end{lemma}
\begin{proof}
\emph{The free group.}\enspace Let $e^{it\partial_x^2}$ be the solution operator of the linear equation $iu_t+u_{xx}=0$; on the Fourier side it is multiplication by $e^{-it\xi^2}$. These operators form a group, and the group is \emph{strongly continuous} on $\Hoo$. This means that each $e^{it\partial_x^2}$ is bounded on $\Hoo$, uniformly for $t$ in bounded intervals, and that $t\mapsto e^{it\partial_x^2}f$ is continuous into $\Hoo$ for each fixed $f\in\Hoo$. (Continuity in operator norm fails: $\norm{e^{it\partial_x^2}-I}_{L^2\to L^2}=2$ for $t\ne0$.) We check the three parts of the $\Hoo$ norm. On $L^2$ the multiplier has modulus $1$, so $e^{it\partial_x^2}$ is unitary, and
\[
\norm{e^{it\partial_x^2}f-f}_{L^2}^2=\frac1{2\pi}\int\abs{e^{-it\xi^2}-1}^2\abs{\hat f(\xi)}^2\dd\xi\to0\qquad(t\to0)
\]
by dominated convergence. The group commutes with $\partial_x$, so the same holds for $f'$. It does not commute with $x$, but
\[
x\,e^{it\partial_x^2}f=e^{it\partial_x^2}\bigl(xf-2itf'\bigr),
\]
because $x$ acts as $i\partial_\xi$ on the Fourier side and $i\partial_\xi\bigl(e^{-it\xi^2}\hat f\bigr)=e^{-it\xi^2}\bigl(i\partial_\xi\hat f+2t\xi\hat f\bigr)$. Hence $\norm{xe^{it\partial_x^2}f}_{L^2}\le\norm{xf}_{L^2}+2\abs t\norm{f'}_{L^2}$, and $xe^{it\partial_x^2}f-xf=(e^{it\partial_x^2}-I)(xf)-2it\,e^{it\partial_x^2}f'\to0$ in $L^2$. So the group is bounded on $\Hoo$ with norm at most $1+2\abs t$, and strongly continuous. We use this in the following form: if $F:[0,T]\to\Hoo$ is continuous, then $t\mapsto\int_0^te^{i(t-s)\partial_x^2}F(s)\dd s$ is continuous into $\Hoo$.
\step{Local existence.} The map $V\mapsto\abs{V}^2V$ is locally Lipschitz on $\Hoo$. By \eqref{eq:G}, $\Go$ is a function of $(t,V)$. It is continuous in $t$ and locally Lipschitz in $V$, with values in the odd $H^1$ functions supported in $[-1,1]$, and it depends continuously on $g_0,g_0',g_0''$. So \eqref{eq:forced} is a semilinear equation with locally Lipschitz right side on $X$, the space of odd functions in $\Hoo$, and the standard contraction argument gives local existence, uniqueness and continuous dependence. We sketch it.

Write $N(t,V)=2\abs V^2V+\Go(t,V)$. By Duhamel's formula, a solution on $[t_0,t_0+\tau]$ with given $V(t_0)\in X$ is a fixed point of the map
\[
(\mathcal KV)(t)=e^{i(t-t_0)\partial_x^2}V(t_0)-i\int_{t_0}^te^{i(t-s)\partial_x^2}N(s,V(s))\dd s.
\]
Fix $T_0>0$ and let $t_0\le T_0$, $\tau\le1$. The group is applied only over time spans of length at most $1$, where its norm on $X$ is at most $m=3$. Let $A=2m\norm{V(t_0)}_X+1$, and let $B$ be the set of continuous $V:[t_0,t_0+\tau]\to X$ with $\sup_t\norm{V(t)}_X\le A$. By the Lipschitz property there are $L$ and $K$, depending only on $A$, $T_0$ and $g_0$, with
\[
\norm{N(t,V)-N(t,W)}_X\le L\norm{V-W}_X,\qquad\norm{N(t,V)}_X\le K\qquad(\norm V_X,\norm W_X\le A).
\]
Hence, for $V,W\in B$,
\[
\sup_t\norm{\mathcal KV}_X\le m\norm{V(t_0)}_X+\tau mK,\qquad\sup_t\norm{\mathcal KV-\mathcal KW}_X\le\tau mL\,\sup_t\norm{V-W}_X.
\]
Choose $\tau$ so small that $\tau mK\le\frac12$ and $\tau mL\le\frac12$. Then $\mathcal K$ maps $B$ into itself and halves distances, so by Banach's fixed point theorem it has exactly one fixed point in $B$. This is the solution on $[t_0,t_0+\tau]$; it is continuous into $X$ by the last statement of the previous step. Four remarks complete the sketch.
\begin{itemize}
\item \emph{Uniqueness} among all continuous $X$-valued solutions, not only those in $B$, follows from the same Lipschitz bound and Gronwall's inequality.
\item \emph{Oddness} is preserved because the group and $N$ map odd functions to odd functions.
\item \emph{Continuation.} The length $\tau$ of the step depends only on $T_0$ and on $\norm{V(t_0)}_X$. So the solution can be continued step by step for as long as $\norm{V(t)}_X$ stays bounded. This is how the a priori bounds are used in the last step of this proof.
\item \emph{Continuous dependence.} $N$ depends continuously on $g_0,g_0',g_0''$ in the sup norm. The fixed point of a contraction depends continuously on such a parameter, so $V(T)$ depends continuously on $g_0$ in the $C^2([0,T])$ norm, and all the more in the $C^3([0,T])$ norm.
\end{itemize}
\step{Regularity.} Differentiating in $t$ gives a linear equation for $V_t$ with forcing in $C(H^1)$ (this uses $g_0^{(3)}$, and $\partial_tG(0,t)=0$) and zero initial value. Its solution in $C(H^1)$ is the limit of the difference quotients of $V$, so $V_t\in C(H^1)$. Then $V_{xx}\in C(L^2)$ by the equation.
\step{Global existence.} The bounds of Lemma~\ref{lem:apriori} hold on the interval of existence and exclude blow-up in $\Hoo$. There is no circularity: the proof of Lemma~\ref{lem:apriori} uses only the regularity just shown on that interval.
\end{proof}

\begin{lemma}[A priori bounds]\label{lem:apriori}
If $g_0,g_0'\in L^2$, $g_0\in L^4$ and $\Gamma$ is bounded, then for all $t\ge0$
\begin{equation}\label{eq:apriori}
\begin{gathered}
\norm{V(t)}_{H^1}\le C,\qquad\norm{xV(t)}_{L^2}\le C(1+t),\\
\abs{w(x,t)}\le C\Gamma(t),\qquad\norm{\Go(t)}_{H^1}+\norm{\Go(t)}_{L^1}\le C\Gamma(t),
\end{gathered}
\end{equation}
with $C$ bounded on sets where these norms of $g_0$ are bounded. Moreover $\int_0^\infty\abs{u_x(0,t)}^2dt<\infty$.
\end{lemma}
\begin{proof}
Let $g_1=u_x(0,\cdot)$ be the unknown Neumann trace, and consider mass, energy and momentum,
\[
M=\int_0^\infty\abs{u}^2dx,\qquad E=\int_0^\infty(\abs{u_x}^2+\abs{u}^4)dx,\qquad P=\im\int_0^\infty\bar uu_x\dd x.
\]
On the full line these are conserved. Here they change only through the wall.
\step{Three identities.} We multiply the equation by $\bar u$, $\bar u_t$ and $\bar u_x$ respectively and integrate by parts, which the regularity in Lemma~\ref{lem:wp} justifies. For the mass, $\partial_t\abs{u}^2=-2\partial_x\im(\bar uu_x)$. For the energy, the integral terms combine into $2\re\int\bar u_t(iu_t)=0$ and leave a boundary term. For the momentum,
\[
P'=-\im(\bar g_0g_0')+2\im\int_0^\infty\bar u_tu_x\dd x=-\im(\bar g_0g_0')-\int_0^\infty\partial_x\bigl(\abs{u_x}^2-\abs{u}^4\bigr)dx.
\]
The result is
\begin{equation}\label{eq:laws}
M'=2\im(\bar g_0g_1),\qquad E'=-2\re(\bar g_1g_0'),\qquad P'=\abs{g_1}^2-\abs{g_0}^4-\im(\bar g_0g_0').
\end{equation}
\step{Closing the loop.} The point is that $\abs{g_1}^2$ appears in $P'$ with a sign, while $P$ is controlled by $M$ and $E$. Put $Y_1(t)=\int_0^t\abs{g_1}^2$. As $M,E,P$ vanish at $t=0$, the Cauchy--Schwarz inequality gives
\[
M\le2\norm{g_0}_{L^2}Y_1^{1/2},\qquad E\le2\norm{g_0'}_{L^2}Y_1^{1/2},\qquad\text{so}\qquad\abs{P}\le M^{1/2}E^{1/2}\le CY_1^{1/2}.
\]
Integrating the third identity, $Y_1\le\abs{P}+C\le CY_1^{1/2}+C$. Hence $Y_1$ is bounded, and so are $M$ and $E$. This gives the $H^1$ bound. With \eqref{eq:G} it gives the bounds on $w$ and $\Go$, since every term of $G$ contains a factor $w$, $w_t$ or $w_{xx}$.
\step{The weight.} Let $\theta_\eps=x^2/(1+\eps x^2)$, a bounded substitute for $x^2$, so $\theta_\eps(0)=0$ and $0\le\theta_\eps'\le2\theta_\eps^{1/2}$. Then
\[
\frac{d}{dt}\int_0^\infty\theta_\eps\abs{u}^2=2\int_0^\infty\theta_\eps'\im(\bar uu_x)\le4\norm{\theta_\eps^{1/2}u}_{L^2}\norm{u_x}_{L^2},
\]
so $\norm{\theta_\eps^{1/2}u}_{L^2}\le Ct$ with $C$ independent of $\eps$. Let $\eps\to0$.
\end{proof}
\begin{inwords}
The solution never becomes large, however strongly the wall pushes. It spreads at most linearly in time, so at time $t$ it essentially lives in a region of size a power of $t$. This is the only information about spreading that the proof needs.
\end{inwords}

\section{Scattering data: notation and two tools}\label{sec:scattering}
\subsection{Definitions}
Let $\sigma_3=\diag(1,-1)$ and $Q=\bigl(\begin{smallmatrix}0&q\\\bar q&0\end{smallmatrix}\bigr)$, so \eqref{eq:lax} reads $\psi_x=(-ik\sigma_3+Q)\psi$. We use the two solutions (\emph{Jost solutions}) fixed by
\begin{align*}
\varphi&=(\varphi_1,\varphi_2)^T\sim(1,0)^Te^{-ikx}\quad(x\to-\infty),\\
\chi&=(\chi_1,\chi_2)^T\sim(0,1)^Te^{ikx}\quad(x\to+\infty).
\end{align*}
Both are analytic in $k$ for $\im k>0$, where both decay in the direction in which they are normalised. The determinant of two solutions does not depend on $x$, and $a=\det(\varphi,\chi)$. This formula defines $a$ also for $\im k>0$. For real $k$, $\abs{a}^2=1+\abs{b}^2$ and $r=b/a$.

We write $a_t,b_t,r_t$ for the data of $q=V(t)$, and $\rho_t=e^{-4ik^2t}r_t$ for the profile. Under $\Phi_t$, $a$ is constant and $r$ is multiplied by $e^{4ik^2t}$, so $\rho$ is constant.

\paragraph{Trace formulae.} The mass and energy can be read off from $a$. For Schwartz $q$ \cite{FT87},
\begin{equation}\label{eq:trace}
\int_\R\log\abs{a}\dd k=\frac\pi2\norm{q}_{L^2}^2,\qquad\int_\R k^2\log\abs{a}\dd k=\frac\pi8\bigl(\norm{q_x}_{L^2}^2+\norm{q}_{L^4}^4\bigr).
\end{equation}
For $q\in\Hoo$ we need only the inequality ``$\le$'', and it follows by approximation. Take Schwartz $q_n\to q$ in $\Hoo$. The right sides converge. Since $\cS$ is continuous on $\Hoo$ and $\Hoo\subset L^\infty$, the reflection coefficients converge uniformly, so $\log\abs{a_n}=-\frac12\log(1-\abs{r_n}^2)\to\log\abs{a}$ pointwise. All integrands are non-negative, and Fatou's lemma gives
\[
\int_\R\log\abs{a}\dd k\le\frac\pi2\norm{q}_{L^2}^2,\qquad\int_\R k^2\log\abs{a}\dd k\le\frac\pi8\bigl(\norm{q_x}_{L^2}^2+\norm{q}_{L^4}^4\bigr)\qquad(q\in\Hoo).
\]
With Lemma~\ref{lem:apriori} this gives
\begin{equation}\label{eq:rL2}
\int(1+k^2)\log\abs{a_t}\dd k\le C,\quad\text{so}\quad\norm{r_t}_{L^2}+\norm{kr_t}_{L^2}\le C,
\end{equation}
because $\abs{r}^2\le-\log(1-\abs{r}^2)=2\log\abs{a}$. So $\log\abs{a_t}\ge0$ has bounded \emph{integral}. What is missing is a bound on its \emph{maximum}.

\paragraph{Symmetry.} If $q$ is odd and $\psi(x)$ solves the system at $k$, then $\psi(-x)$ solves it at $-k$. Hence $S(-k)=S(k)^{-1}$ for the scattering matrix $S$ below, that is, for real $k$,
\[
a(-k)=\overline{a(k)},\qquad b(-k)=-b(k),\qquad r(-k)=-r(k)\,a(k)/\overline{a(k)}.
\]
So $\abs{r}$ is even and $r(0)=0$, but $r$ itself is in general not odd.

\paragraph{The series.} We remove the free oscillation from \eqref{eq:lax}. Let $k$ be real and put $\Psi(x)=e^{ikx\sigma_3}\psi(x)$, that is, $\Psi_1=e^{ikx}\psi_1$ and $\Psi_2=e^{-ikx}\psi_2$. Then $\Psi_x=e^{ikx\sigma_3}(ik\sigma_3\psi+\psi_x)=e^{ikx\sigma_3}Q\psi$, so $\psi$ solves \eqref{eq:lax} exactly when
\[
\Psi_x=\widetilde Q(x)\Psi,\qquad\widetilde Q(x)=e^{ikx\sigma_3}Q(x)e^{-ikx\sigma_3}=\begin{pmatrix}0&q(x)e^{2ikx}\\\overline{q(x)}e^{-2ikx}&0\end{pmatrix}.
\]
In components, $\Psi_1'=q\,e^{2ikx}\Psi_2$ and $\Psi_2'=\bar q\,e^{-2ikx}\Psi_1$. Where $q=0$, $\Psi$ is constant; this is the point of the substitution.

Let $M(x,y)$ be the matrix solution of the new equation in $x$ with $M(y,y)=I$, so that $\Psi(x)=M(x,y)\Psi(y)$ for every solution. Integrating the equation from $y$ to $x$ gives
\[
M(x,y)=I+\int_y^x\widetilde Q(x_1)M(x_1,y)\dd x_1.
\]
Now insert this formula into itself: on the right, $M(x_1,y)$ is in turn $I+\int_y^{x_1}\widetilde Q(x_2)M(x_2,y)\dd x_2$, so
\[
M(x,y)=I+\int_y^x\widetilde Q(x_1)\dd x_1+\int_y^x\!\!\int_y^{x_1}\widetilde Q(x_1)\widetilde Q(x_2)M(x_2,y)\dd x_2\dd x_1.
\]
Repeat this. The term produced at the $n$th step is the integral of $\widetilde Q(x_1)\cdots\widetilde Q(x_n)$ over $x>x_1>\dots>x_n>y$, with the factors in the order of their arguments, the largest on the left. Since $\abs{\widetilde Q}=\abs q$ for real $k$, and the ordered region is one of $n!$ equal parts of a cube, this term is at most $\frac1{n!}\bigl(\int_y^x\abs q\bigr)^n\le\ell^n/n!$ in norm, with $\ell=\norm q_{L^1}$. So the series converges, uniformly in $x$, $y$ and $k$, and we may let $y\to-\infty$ and $x\to+\infty$. The limit $S=\lim M(x,y)$ is the scattering matrix:
\begin{equation}\label{eq:series}
S=I+\sum_{n\ge1}S_n,\qquad S_n=\int_{x_1>\dots>x_n}\widetilde Q(x_1)\cdots\widetilde Q(x_n)\dd x.
\end{equation}
It takes the constant value of $\Psi$ at $-\infty$ to its constant value at $+\infty$.

The entries of $S$ are $a,b$ and their conjugates. Indeed, for the Jost solution $\varphi$ we have $e^{ikx\sigma_3}\varphi\to(1,0)^T$ as $x\to-\infty$ and $e^{ikx\sigma_3}\varphi\to(a,b)^T$ as $x\to+\infty$, by the definition of $a$ and $b$ in Section~\ref{sec:nft}. So the first column of $S$ is $(a,b)^T$. Exchanging the two components and taking complex conjugates maps solutions of the new equation to solutions, so the second column is $(\bar b,\bar a)^T$:
\[
S=\begin{pmatrix}a&\bar b\\b&\bar a\end{pmatrix},\qquad\det S=\abs a^2-\abs b^2=1.
\]
The determinant is $1$ because $\widetilde Q$ has trace zero. In the same way $e^{ikx\sigma_3}\chi$ tends to $(0,1)^T$ at $+\infty$ and to $S^{-1}(0,1)^T=(-\bar b,a)^T$ at $-\infty$, which gives $\det(\varphi,\chi)=a$ again. Three features of \eqref{eq:series} will be used.
\begin{enumerate}[label=(\roman*)]
\item \emph{Factorisation.} If the line is cut at some points, $S$ is the product of the scattering matrices of the pieces, in the same order. This is $M(x,y)=M(x,z)M(z,y)$.
\item \emph{Phases.} The nonzero entries of $S_n$ are integrals of products of $n$ factors $q$ or $\bar q$ against $e^{\pm2ik(x_1-x_2+x_3-\cdots)}$. The signs alternate because a product of off-diagonal matrices takes the entries $qe^{2ikx}$ and $\bar qe^{-2ikx}$ in turn.
\item \emph{Parity.} $S_n$ is off-diagonal for $n$ odd and diagonal for $n$ even.
\end{enumerate}

\subsection{Bounds in \texorpdfstring{$k$}{k}}
\begin{lemma}[$k$-derivative and $L^2$ bounds]\label{lem:kbounds}
Let $\ell=\norm{q}_{L^1}$. Then, entry by entry,
\[
\norm{\partial_kS}_{L^2_k}\le2\sqrt\pi\,(1+\ell)e^\ell\norm{xq}_{L^2},\qquad\norm{S-I}_{L^2_k}\le\sqrt\pi\,e^\ell\norm{q}_{L^2},\qquad\norm{S-I}_{L^\infty_k}\le e^\ell-1.
\]
\end{lemma}
\begin{proof}
The last bound is immediate, since the ordered integral of $\abs{q(x_1)}\cdots\abs{q(x_n)}$ is $\ell^n/n!$.

For the first, suppose $q$ has compact support. In $S_n$, $\partial_k$ then brings down the factor $\pm2i\sum_j(-1)^{j+1}x_j$. Take one $j$ and hold the other variables fixed, in their order. The integral over $x_j$ runs over an interval $I$ and equals, up to a factor of modulus one, the Fourier transform at $\pm2k$ of $x\,q\,\one_I$ or $x\,\bar q\,\one_I$. By Plancherel its $L^2_k$ norm is at most $\sqrt\pi\norm{xq}_{L^2}$. By Minkowski, the integral over the other $n-1$ ordered variables costs at most $\ell^{n-1}/(n-1)!$. Summing over $j$,
\[
\norm{\partial_kS_n}_{L^2}\le2\sqrt\pi\,\frac{n\,\ell^{n-1}}{(n-1)!}\,\norm{xq}_{L^2},\qquad\sum_{n\ge1}\frac{n\ell^{n-1}}{(n-1)!}=(1+\ell)e^\ell.
\]
For general $q\in L^1$ with $xq\in L^2$, truncate: $S$ converges uniformly, the derivatives stay bounded in $L^2$, and the bound passes to the weak limit. The second bound is the same argument without the factor $x_j$, applied to $x_1$ and every $n\ge1$.
\end{proof}
\begin{inwords}
Decay of $q$ in $x$ turns into smoothness of the scattering data in $k$, as for the Fourier transform. The price is a factor exponential in $\norm{q}_{L^1}$. So the lemma is only useful where $\norm{q}_{L^1}$ is small, and we shall apply it only to the far tails of $V$.
\end{inwords}

\subsection{Differentiation in time}
\begin{lemma}[Differentiation in time]\label{lem:time}
Let $F:\Hoo\to\C$ be $C^1$ and invariant under $\Phi_t$. Then $t\mapsto F(V(t))$ is $C^1$ and $\frac{d}{dt}F(V(t))=dF(V(t))[-i\Go(t)]$. This applies to $F(q)=\log a(k;q)$ for each $k$ with $\im k>0$, and to $F(q)=\log\abs{a(k;q)}$ for each real $k$. For each real $k$, $\rho_t(k)$ is $C^1$ in $t$ with $\partial_t\rho_t(k)=e^{-4ik^2t}\,dr(k;V(t))[-i\Go(t)]$.
\end{lemma}
\begin{inwords}
Write $V_t=(\text{free evolution})-i\Go$. A quantity conserved by the free evolution changes only because of the force. The lemma makes this precise at the available regularity.
\end{inwords}
\begin{proof}
\emph{Comparison with the free flow.}\enspace Fix $t$ and let $h>0$. Subtracting the Duhamel formulae of $V(t+h)$ and $\Phi_hV(t)$,
\begin{multline*}
V(t+h)-\Phi_hV(t)=-i\int_0^he^{i(h-\tau)\partial_x^2}\Go(t+\tau)\dd\tau\\
-2i\int_0^he^{i(h-\tau)\partial_x^2}\bigl(\abs{V}^2V(t+\tau)-\abs{\Phi_\tau V(t)}^2\Phi_\tau V(t)\bigr)d\tau.
\end{multline*}
$\Go$ is continuous into $\Hoo$ and the group is strongly continuous there (proof of Lemma~\ref{lem:wp}). So $e^{i(h-\tau)\partial_x^2}\Go(t+\tau)\to\Go(t)$ in $\Hoo$ as $h\to0$, uniformly in $0\le\tau\le h$, and the first term is $-ih\Go(t)+o(h)$ in $\Hoo$. The left side is therefore $O(h)$ by Gronwall, and the second term is $O(h^2)$. Hence $V(t+h)=\Phi_hV(t)-ih\Go(t)+o(h)$.
\step{Invariant functions.} By invariance,
\[
F(V(t+h))-F(V(t))=F(V(t+h))-F(\Phi_hV(t))=h\,dF(V(t))[-i\Go(t)]+o(h),
\]
using $\Phi_hV(t)\to V(t)$ and continuity of $dF$. So the continuous function $F(V(t))$ has a continuous right derivative, and is $C^1$.
\step{Application.} The functions $a(k;\cdot)$ ($\im k\ge0$) and $b(k;\cdot)$ ($k$ real) are given by convergent power series in $(q,\bar q)$ on $L^1\supset\Hoo$, hence are $C^1$. Moreover $a\ne0$ in $\im k>0$ by the proof of Lemma~\ref{lem:offaxis}, which uses only the system \eqref{eq:lax}, and $\abs{a}\ge1$ on $\R$. The half-plane is simply connected, so $\log a$ is well defined with $\log a\to0$ at infinity. For real $k$, $\log\abs a=\frac12\log(a\bar a)$ is $C^1$ because $\abs a\ge1$. For $\rho$, use $r(k;\Phi_hV(t))=e^{4ik^2h}r(k;V(t))$ in the same way.
\end{proof}

\section{The uniform bound on \texorpdfstring{$a$}{a}}\label{sec:uniform}
This section is the heart of the paper. We first prove the direct estimate \eqref{eq:directidea} on the real axis. It gives the uniform bound \eqref{eq:goal} for exponentially decaying data. The rest of the section proves \eqref{eq:goal} for data that decay only like a power of $t$.

\subsection{The direct estimate on the axis, and exponentially decaying data}
\begin{lemma}[Direct estimate]\label{lem:direct}
There are constants $C_1,C_2$, depending only on the norms of $g_0$ in Lemma~\ref{lem:apriori}, such that for all $t\ge0$ and all real $k$
\[
\norm{V(t)}_{L^1}\le C_1\sqrt{1+t},\qquad\bigl|\partial_t\log\abs{a_t(k)}\bigr|\le C_2\,e^{C_1\sqrt{1+t}}\,\Gamma(t).
\]
\end{lemma}
\begin{proof}
\emph{The $L^1$ norm.}\enspace Split the line at $\abs x=R$ and use the Cauchy--Schwarz inequality on each part:
\[
\norm{V}_{L^1}\le\sqrt{2R}\,\norm{V}_{L^2}+\sqrt2\,R^{-1/2}\norm{xV}_{L^2}.
\]
By \eqref{eq:apriori}, $\norm{V(t)}_{L^2}\le C$ and $\norm{xV(t)}_{L^2}\le C(1+t)$. Take $R=1+t$.
\step{Jost solutions on the axis.} Let $k$ be real, $q\in L^1$ and $\ell=\norm q_{L^1}$. With $\Sigma=\abs{\varphi_1}^2+\abs{\varphi_2}^2$, the system \eqref{eq:lax} gives $\Sigma'=4\re(q\varphi_2\bar\varphi_1)\le2\abs q\Sigma$, and $\Sigma(-\infty)=1$. So, by Gronwall's inequality, $\Sigma(x)\le\exp\bigl(2\int_{-\infty}^x\abs q\bigr)$. In the same way $\abs{\chi_1}^2+\abs{\chi_2}^2\le\exp\bigl(2\int_x^\infty\abs q\bigr)$. Multiplying, and using the Cauchy--Schwarz inequality in $\C^2$,
\[
\abs{\varphi_1\chi_1}+\abs{\varphi_2\chi_2}\le e^{\ell}\qquad\text{for all }x.
\]
\step{The derivative.} Varying $q$ changes $a$ by $\delta a=\int\det(\delta Q\,\varphi,\chi)\dd x=\int(\delta q\,\varphi_2\chi_2-\delta\bar q\,\varphi_1\chi_1)\dd x$. By Lemma~\ref{lem:time} with $F=\log\abs a$, only the forced part $-i\Go$ of $V_t$ contributes, so
\[
\partial_t\log\abs{a_t(k)}=\re\int\frac{-i\Go\,\varphi_2\chi_2-i\Gob\,\varphi_1\chi_1}{a_t(k)}\dd x.
\]
Since $\abs{a_t}\ge1$ on $\R$, the last two displays give $\bigl|\partial_t\log\abs{a_t(k)}\bigr|\le e^{\norm{V(t)}_{L^1}}\norm{\Go(t)}_{L^1}$. Insert the first part and $\norm{\Go}_{L^1}\le C\Gamma$ from \eqref{eq:apriori}.
\end{proof}

\begin{corollary}[Uniform bound for exponentially decaying data]\label{cor:direct}
With $C_1,C_2$ as in Lemma~\ref{lem:direct}, suppose that
\[
I:=\int_0^\infty e^{C_1\sqrt{1+t}}\,\Gamma(t)\dd t<\infty.
\]
Then $\sup_{t\ge0}\sup_{k\in\R}\log\abs{a_t(k)}\le C_2I$, and hence $\sup_t\sup_k\abs{r_t(k)}\le1-\varepsilon_0$ for some $\varepsilon_0>0$. In particular this holds whenever $\Gamma(t)\le Ce^{-\gamma t}$ for some $\gamma>0$, that is, for every $g_0\in\mathcal D_\gamma$.
\end{corollary}
\begin{proof}
$V(0)=0$, so $a_0\equiv1$. Integrate Lemma~\ref{lem:direct} in time. Then use $1-\abs r^2=\abs a^{-2}$.
\end{proof}

\paragraph{What this means for exponentially decaying data.} The uniform bound \eqref{eq:goal} is the only step of the whole proof in which the size of the data is an obstacle; everything in Sections~\ref{sec:convergence} and~\ref{sec:proofs} uses it only through the number $\varepsilon_0$. Corollary~\ref{cor:direct} therefore essentially settles the special case of exponential decay: \emph{for $g_0\in\mathcal D_\gamma$, Theorem~\ref{thm:exp} follows from the direct estimate of Lemma~\ref{lem:direct}, together with Sections~\ref{sec:convergence} and~\ref{sec:proofs}, and Lemmas~\ref{lem:offaxis} and~\ref{lem:spikes} and Proposition~\ref{prop:uniform} are not needed for it.} The same is true whenever $I<\infty$, for instance for $\Gamma(t)\le Ce^{-t^\beta}$ with $\beta>\frac12$.

The remaining three subsections are needed only when $I=\infty$. That is the case for data with power-law decay, and it can be the case for Schwartz data, such as $g_0(t)\sim e^{-t^{1/4}}$. For such data the direct estimate gives no bound that is uniform in time, and we leave the real axis.

\subsection{Leaving the axis}
\begin{lemma}[Off the axis the forcing costs only a power]\label{lem:offaxis}
For $\im k=\kappa\in(0,1]$: $\abs{\partial_t\log a_t(k)}\le C\kappa^{-1}\Gamma(t)$.
\end{lemma}
\begin{proof}
\emph{The derivative.}\enspace Varying $q$ changes $a$ by $\delta a=\int\det(\delta Q\,\varphi,\chi)\dd x$. By Lemma~\ref{lem:time}, only the forced part $-i\Go$ of $V_t$ contributes, so
\begin{equation}\label{eq:dloga}
\partial_t\log a=\int\frac{-i\Go\,\varphi_2\chi_2-i\Gob\,\varphi_1\chi_1}{a}\dd x.
\end{equation}
We must bound the two quotients. Put $s_-=\varphi_2/\varphi_1$ and $s_+=\chi_1/\chi_2$; these are the reflection coefficients of the parts of $V$ to the left and to the right of $x$. Then $a=\varphi_1\chi_2-\varphi_2\chi_1=\varphi_1\chi_2(1-s_-s_+)$, so the quotients are
\[
\frac{s_-}{1-s_-s_+}\qquad\text{and}\qquad\frac{s_+}{1-s_-s_+}.
\]
They are harmless as long as $\abs{s_\pm}$ stays away from $1$.
\step{Damping keeps $\abs{s_\pm}$ away from $1$.} Let $D=\abs{\varphi_1}^2-\abs{\varphi_2}^2$ and $\Sigma=\abs{\varphi_1}^2+\abs{\varphi_2}^2$. The system \eqref{eq:lax} at $\im k=\kappa$ gives
\[
D'=2\kappa\Sigma,\qquad\Sigma'=2\kappa D+4\re(q\varphi_2\bar\varphi_1)\le2(\kappa+\norm{q}_\infty)\Sigma.
\]
The second relation says that $\Sigma$ cannot grow too fast: by Gronwall's inequality, $\Sigma(y)\ge\Sigma(x)e^{-2(\kappa+\norm{q}_\infty)(x-y)}$ for $y\le x$. Insert this in the first. Since $D(-\infty)=0$,
\[
D(x)=2\kappa\int_{-\infty}^x\Sigma\dd y\ \ge\ \frac{\kappa}{\kappa+\norm{q}_\infty}\Sigma(x),\qquad\text{so}\qquad1-\abs{s_-(x)}^2=\frac{D}{\abs{\varphi_1}^2}\ge\theta:=\frac{\kappa}{\kappa+\norm{q}_\infty}.
\]
The same holds for $s_+$, by reflection. Hence $\abs{s_-s_+}\le1-\theta$. In particular $a\ne0$, and
\[
\abs{1-s_-s_+}^{-1}\le\theta^{-1}=1+\norm{q}_\infty/\kappa.
\]
\step{Conclusion.} Insert this in \eqref{eq:dloga}. By Lemma~\ref{lem:apriori}, $\norm{V}_\infty\le C$ and $\norm{\Go}_{L^1}\le C\Gamma$, so
\[
\abs{\partial_t\log a_t(k)}\le2\bigl(1+\norm{V}_\infty/\kappa\bigr)\norm{\Go}_{L^1}\le C\kappa^{-1}\Gamma(t).\qedhere
\]
\end{proof}
\begin{inwords}
The scattering interpretation makes sense mostly for real $k$. But it can be defined for general complex $k$. On the real axis the incoming waves pass through the whole solution undamped, and their size can grow exponentially with the amount of solution they cross. At height $\im k=\kappa$ they are damped at rate $\kappa$. What matters is then the \emph{height} of the solution, $\norm{V}_\infty$, which is bounded, and not its $L^1$ norm, which may grow.
\end{inwords}

\subsection{Returning to the axis}
\begin{lemma}[No narrow spikes on the axis]\label{lem:spikes}
Let $Y(T)=\sup_\R\log\abs{a_T}$. Fix $\eps\in(0,1)$ and put $\kappa=T^{-2-4\eps}$. For $T$ large,
\[
Y(T)\le(1+CT^{-\eps})\sup_{k\in\R}\log\abs{a_T(k+i\kappa)}+CT^{-\eps}.
\]
\end{lemma}
\begin{proof}
Three lengths are involved: the spatial cutoff $R$, the width $\delta$ of a localized spike in $k$, and the height $\kappa$. We take
\[
R=T^{2+2\eps},\qquad\delta=T^{-\eps}/R,\qquad\kappa=T^{-\eps}\delta=T^{-2-4\eps}.
\]
\step{Step 1: cut off the tails.} By \eqref{eq:apriori} and Cauchy--Schwarz,
\[
\eta:=\int_{\abs{x}>R}\abs{V}\dd x\le\sqrt2\,R^{-1/2}\norm{xV}_{L^2}\le CT^{-\eps}.
\]
By property (i) of the series \eqref{eq:series}, $S=S_{>R}\,S_R\,S_{<-R}$, where $S_R$ belongs to $V\one_{[-R,R]}$ and $\norm{S_{>R}-I}+\norm{S_{<-R}-I}\le C\eta$ for real $k$. Indeed, $S_{>R}$ and $S_{<-R}$ are the scattering matrices of the two tails $V\one_{x>R}$ and $V\one_{x<-R}$, whose $L^1$ norms add up to $\eta$. By the third bound of Lemma~\ref{lem:kbounds}, a scattering matrix differs from $I$ by at most $e^\ell-1$, where $\ell$ is the $L^1$ norm of its potential, and $e^\ell-1\le2\ell$ for $\ell\le1$. As $\eta\le CT^{-\eps}\le1$ for $T$ large, the sum is at most $2\eta$. Since $\abs{a_R}^2=1+\abs{b_R}^2$ on $\R$, we have $\abs{b_R}\le\abs{a_R}$, so every entry of $S_R$ is at most $\abs{a_R}$ in modulus and $\norm{S_R}\le2\abs{a_R}$. The error is therefore \emph{multiplicative}: $\abs{a-a_R}\le C\eta\abs{a_R}$, and
\[
\bigl|\log\abs{a}-\log\abs{a_R}\bigr|\le C\eta\quad\text{on }\R.
\]
This is important, since $\abs{a}$ may be very large.
\step{Step 2: a truncated solution has no localized spike in $k$ narrower than $1/R$.} By property (ii), $b_R$ is an integral of exponentials $e^{\pm2ik(x_1-x_2+x_3-\cdots)}$ with an odd number of ordered points of $[-R,R]$. Their alternating sum again lies in $[-R,R]$. So $b_R$ is entire of exponential type at most $2R$, and it is bounded on $\R$. Bernstein's inequality \cite{Boas54} gives $\norm{b_R'}_\infty\le2R\norm{b_R}_\infty$; Appendix~\ref{app:bernstein} states it and checks its hypotheses.

If $b_R\equiv0$, then $\abs{a_R}=1$ on $\R$, so $Y(T)\le C\eta\le CT^{-\eps}$ by Step 1, and there is nothing to prove. Otherwise $\abs{b_R}$ attains its maximum: it is continuous, and $b_R(k)\to0$ as $k\to\pm\infty$, by the Riemann--Lebesgue lemma for each term of the uniformly convergent series \eqref{eq:series}. Let the maximum be at $k_*$. Then
\[
\abs{b_R(k)}\ge(1-2R\delta)\abs{b_R(k_*)}=(1-2T^{-\eps})\abs{b_R(k_*)}\qquad\text{for }\abs{k-k_*}\le\delta.
\]
Let $f=\log\abs{a_T}$ on $\R$. We have $\log\abs{a_R}=\frac12\log(1+\abs{b_R}^2)$, which is also maximal at $k_*$. Shrinking $\abs{b_R}$ by a factor $\lambda=1-2T^{-\eps}\in(0,1)$ lowers it by at most $\abs{\log\lambda}$, because $1+\lambda^2B^2\ge\lambda^2(1+B^2)$. So Step 1, used once at $k$ and once at the supremum, gives
\[
f(k)\ge Y(T)-CT^{-\eps}\qquad(\abs{k-k_*}\le\delta).
\]
\step{Step 3: look from height $\kappa$.} The function $\log\abs{a_T}$ is harmonic in $\im k>0$ (there are no zeros), continuous up to $\R$ and zero at infinity. So it is the Poisson integral of $f$, that is, an average of the boundary values:
\[
\log\abs{a_T(k_*+i\kappa)}=\frac1\pi\int_\R\frac{\kappa}{(s-k_*)^2+\kappa^2}\,f(s)\dd s.
\]
The weight has total mass $1$, and at most $\frac2\pi\kappa/\delta=\frac2\pi T^{-\eps}$ of it lies outside $\abs{s-k_*}\le\delta$. As $f\ge0$, we may discard that part, and
\[
\log\abs{a_T(k_*+i\kappa)}\ge(1-T^{-\eps})\bigl(Y(T)-CT^{-\eps}\bigr)
\]
(if the last bracket is negative, this is trivial). Solving for $Y(T)$ gives the claim.
\end{proof}
\begin{inwords}
Step 2 says that a peak of $\abs{a_T}$ on the axis cannot be a thin needle: around its top there is a plateau of width at least $\delta$ on which $\log\abs{a_T}$ is almost maximal.

Step 3 moves from the axis to the point $k_*+i\kappa$ just above the top of the peak. The value of $\log\abs{a_T}$ there is a weighted average of its values on the axis, and almost all of the weight lies within a distance of a few $\kappa$ from $k_*$. We chose $\kappa$ much smaller than $\delta$. So nearly all of the weight falls on the plateau, where the values are almost maximal. The small part that falls outside can only help, because $\log\abs{a_T}\ge0$ on the whole axis. Hence the value at height $\kappa$ is almost as large as the maximum on the axis.

In the other direction, a value above the axis never exceeds the maximum on the axis. So the maximum on the axis and the maximum at height $\kappa$ are nearly equal, and we may work at height $\kappa$, where Lemma~\ref{lem:offaxis} applies.
\end{inwords}

\subsection{Doubling the time}
\begin{proposition}\label{prop:uniform}
If $\Gamma(t)=O(t^{-\alpha})$ with $\alpha>3$, then $\sup_{t\ge0}\sup_{k\in\R}\abs{a_t(k)}<\infty$. Hence $\sup_t\sup_k\abs{r_t(k)}\le1-\varepsilon_0$ for some $\varepsilon_0>0$.
\end{proposition}
\begin{proof}
Let $T_0$ be large, $T\in[T_0,2T_0]$ and $\kappa=T^{-2-4\eps}$. Integrate Lemma~\ref{lem:offaxis} from $T_0$ to $T$ at height $\kappa$. By the maximum principle, $\log\abs{a_{T_0}}$ at height $\kappa$ is at most its supremum $Y(T_0)$ on the axis. So
\[
\log\abs{a_T(k+i\kappa)}\le\log\abs{a_{T_0}(k+i\kappa)}+C\kappa^{-1}\int_{T_0}^T\Gamma\dd t\ \le\ Y(T_0)+CT_0^{\,3+4\eps-\alpha}.
\]
The exponent is the sum of $2+4\eps$ from $\kappa^{-1}$ and $1-\alpha$ from the integral. Choose $\eps\in(0,1)$ with $5\eps\le\alpha-3$, so that the last term is at most $CT_0^{-\eps}$. With Lemma~\ref{lem:spikes},
\begin{equation}\label{eq:doubling}
Y(T)\le(1+CT_0^{-\eps})\,Y(T_0)+CT_0^{-\eps}\qquad(T_0\le T\le2T_0).
\end{equation}
Apply this with $T_0=2^j$, $j=j_0,j_0+1,\dots$ Since $\sum_j2^{-j\eps}<\infty$, the product $\prod_j(1+C2^{-j\eps})$ and the sum of the error terms converge, and $Y$ stays bounded for $t\ge2^{j_0}$. On $[0,2^{j_0}]$, $Y$ is bounded because $\norm{V(t)}_{L^1}$ is. Finally, recall that $1-\abs{r}^2=\abs{a}^{-2}$ by \eqref{eq:ra}; so the bound on $\abs{a_t}$ gives $\sup_t\sup_k\abs{r_t(k)}\le1-\varepsilon_0$.
\end{proof}
\begin{remark}
On the real axis the forcing can act with a constant that is exponential in $\norm{V}_{L^1}$ (Lemma~\ref{lem:direct}). At height $\kappa$ it acts with constant $\kappa^{-1}$, and Lemma~\ref{lem:spikes} shows that nothing is lost in returning to the axis when $\kappa$ is a suitable power of $1/T$. The defocusing sign matters: $\abs{s_\pm}<1$ and $\log\abs{a}\ge0$ both fail in the focusing case.
\end{remark}

\section{Convergence of the scattering data}\label{sec:convergence}
From here on, constants may depend on $\varepsilon_0$. We show that the profile $\rho_t$ converges in $\Hoo$. Its time derivative is an integral of $\Go$ against squares of the normalised Jost solution $n=\varphi e^{iky}/a$ over $\abs{y}\le1$. So we need bounds on $n$ and $\partial_kn$ near $y=0$. They come in two steps: smoothness of $r_t$ in $k$ (Lemma~\ref{lem:rprime}), then of the solution of the Riemann--Hilbert problem (Lemma~\ref{lem:rh}).

Recall that $\rho_t=e^{-4ik^2t}r_t$ is the profile of $r_t$: the reflection coefficient $r_t$ of $V(t)$ with its free oscillation $e^{4ik^2t}$ removed. Without forcing, $\rho_t$ would not depend on $t$.

\begin{lemma}\label{lem:rprime}
$\norm{\partial_kr_t}_{L^2}+\norm{\partial_k\rho_t}_{L^2}\le C(1+t)^2$.
\end{lemma}
\begin{proof}
Take $R=C_0(1+t)^2$ and write $S=S_>S_RS_<$ for the parts $x>R$, $\abs{x}\le R$, $x<-R$ of $V(t)$. The two outer parts have small $L^1$ norm. Indeed, by the Cauchy--Schwarz inequality and \eqref{eq:apriori},
\[
\int_{\abs x>R}\abs V\dd x=\int_{\abs x>R}\frac1{\abs x}\,\abs{xV}\dd x\le\Bigl(\int_{\abs x>R}\frac{dx}{x^2}\Bigr)^{1/2}\norm{xV}_{L^2}=\sqrt{\frac2R}\,\norm{xV}_{L^2}\le\frac{\sqrt2\,C(1+t)}{\sqrt{C_0}\,(1+t)},
\]
which is at most $1$ once $C_0\ge2C^2$. So far from the origin there is little of $V$ in the $L^1$ sense, because $xV$ is square-integrable. ``Small'' here means at most $1$: the factors $e^\ell$ and $(1+\ell)e^\ell$ in Lemma~\ref{lem:kbounds} are then bounded by $2e$, so that lemma gives bounds for the outer parts with harmless constants. The middle part has compact support, so Bernstein's inequality applies.
\step{Outer factors.} By Lemma~\ref{lem:kbounds}, $S_>$ and $S_<$ are bounded, their off-diagonal entries are bounded in $L^2$, and $\norm{\partial_kS_>}_{L^2}+\norm{\partial_kS_<}_{L^2}\le C\norm{xV}_{L^2}\le C(1+t)$.
\step{Middle factor.} By Proposition~\ref{prop:uniform}, $\norm{S}_\infty\le C$, so $\norm{S_R}_\infty\le C$ as $S_R=S_>^{-1}SS_<^{-1}$. Also $\norm{b_t}_{L^2}\le\norm{a_t}_\infty\norm{r_t}_{L^2}\le C$. In the off-diagonal entry of $S_>^{-1}SS_<^{-1}$ every product contains an off-diagonal entry of one of the three factors, so $\norm{b_R}_{L^2}\le C$. By \eqref{eq:series}, $b_R$ and $a_R$ are entire of exponential type at most $2R$ and $4R$. The reason is that each term of the series is an integral of exponentials $e^{\pm2iks}$ with $s=x_1-x_2+\dots\pm x_n$ and all $x_j\in[-R,R]$; for the terms of $b_R$ ($n$ odd) one finds $s\in[-R,R]$, and for those of $a_R$ ($n$ even) $s\in[0,2R]$. For complex $k$ such an exponential is at most $e^{2R\abs{\im k}}$, respectively $e^{4R\abs{\im k}}$, in modulus, and the series still converges. The details are in Appendix~\ref{app:bernstein}. Bernstein's inequality in $L^2$ and in $L^\infty$ (\cite{Boas54}, Appendix~\ref{app:bernstein}) gives $\norm{b_R'}_{L^2}+\norm{a_R'}_{L^\infty}\le CR$.
\step{Product.} Differentiate $S=S_>S_RS_<$. Terms with $\partial_kS_>$ or $\partial_kS_<$ are $O(1+t)$ in $L^2$. Terms with $b_R'$ are $O(R)$ in $L^2$. In the entry $b$, a term with $a_R'$ or $\overline{a_R}'$ also contains an off-diagonal entry of $S_>$ or $S_<$, so it is $O(R)$ in $L^2$. Hence $\norm{b'}_{L^2}\le CR$. In the entry $a$ the same terms give $a'=A_1+A_2$ with $\norm{A_1}_{L^2}+\norm{A_2}_{L^\infty}\le CR$. Since $b\in L^2\cap L^\infty$ with bounded norms and $\abs{a}\ge1$,
\[
\norm{r'}_{L^2}=\bignorm{\frac{b'}a-\frac{b\,a'}{a^2}}_{L^2}\le CR.
\]
For $\rho_t$ the phase adds $8t\norm{kr_t}_{L^2}\le Ct$ by \eqref{eq:rL2}.
\end{proof}

\paragraph{The Riemann--Hilbert problem.} For fixed $y$ there is a $2\times2$ matrix $m(y,k)$, analytic in $k$ off the real axis, with $m\to I$ as $k\to\infty$, whose boundary values $m_\pm$ from above and below satisfy
\begin{equation}\label{eq:rh}
m_+=m_-\sv,\qquad\sv=\begin{pmatrix}1-\abs{r}^2&-\bar re^{-2iky}\\re^{2iky}&1\end{pmatrix}.
\end{equation}
Its first column in $\im k>0$ is $n=\varphi e^{iky}/a$, its second is $\chi e^{-iky}$, and $q(y)$ is read off from the $1/k$ term of $m$ at infinity: if $m=I+m^{[1]}/k+o(1/k)$, then $q(y)=2i\,(m^{[1]})_{12}$. Since $\det\sv=1$, also $\det m=1$.

\begin{lemma}\label{lem:rh}
Let $m_\pm(y,k)$ be the boundary values of the Riemann--Hilbert solution for $V(t)$, with $r=r_t$ in \eqref{eq:rh}. Then $\norm{m_\pm(y,\cdot)-I}_{L^2_k}\le C$ for all $y\in\R$, $t\ge0$, and $\norm{m_\pm(y,\cdot)-I}_{H^1_k}\le C(1+t)^4$ for $\abs{y}\le1$.
\end{lemma}
\begin{proof}
\emph{A linear equation with a contraction.}\enspace Factor the jump as $\sv=(I-\sw_-)^{-1}(I+\sw_+)$ with
\[
\sw_-=\begin{pmatrix}0&-\bar r_te^{-2iky}\\0&0\end{pmatrix},\qquad\sw_+=\begin{pmatrix}0&0\\r_te^{2iky}&0\end{pmatrix}.
\]
Let $C^\pm$ be the Cauchy projections, which split a function on $\R$ into parts analytic above and below. In the Beals--Coifman form \cite{BC84}, \cite[(2.5) and Proposition 2.6]{DZ03}, $\mu=I+C_\sw\mu$ with $C_\sw f=C^+(f\sw_-)+C^-(f\sw_+)$, and $m_\pm=\mu\,(I\pm\sw_\pm)$. (In \cite{DZ03} the spectral variable is $z=-2k$ and the solution is normalised as $x\to-\infty$; ours is normalised as $x\to+\infty$, which exchanges the triangularity of the two factors. The general theory of \cite[Section 2]{DZ03} applies to either.) The two terms act on different entries, and $\norm{C^\pm}_{L^2\to L^2}=1$, so
\[
\norm{C_\sw}_{L^2\to L^2}\le\sup\abs{r_t}\le1-\varepsilon_0,
\]
as in \cite[(2.18), (2.19)]{DZ03}. This is where the uniform bound of Section~\ref{sec:uniform} is used. Hence $f=\mu-I$ satisfies $\norm{f}_{L^2}\le C\norm{r_t}_{L^2}\le C$, uniformly in $y$ and $t$.
\step{The derivative.} First, $f\in H^1_k$ with some finite norm, for the following reason. The columns of $\mu=m_+(I+\sw_+)^{-1}$ are $\tilde\chi e^{iky}$ and $\chi e^{-iky}$: the Jost solution $\chi$ and its conjugate partner $\tilde\chi\sim(1,0)^Te^{-ikx}$, both normalised at $+\infty$, times exponentials (compare the remark after (2.1) in \cite{Zhou98}). They are given by series like \eqref{eq:series} over $y<x_n<\dots<x_1$ with phases $\pm2k(y-x_n+\cdots)$ or $\pm2k(x_1-x_2+\cdots)$, so the proof of Lemma~\ref{lem:kbounds} bounds $f$ and $\partial_kf$ in $L^2_k$ for each fixed $y$; this is also shown in the proof of \cite[Theorem 3.2]{DZ03}. As $\norm{C_\sw}<1$, the $L^2$ solution of the equation is unique, so it is this $f$.

Now we make the bound quantitative, following \cite[p.~1055]{DZ03}. The Cauchy projections commute with $\partial_k$, so $(1-C_\sw)f'=C_{\sw'}(I+f)$. By the Gagliardo--Nirenberg inequality in one dimension, $\norm{f}_{L^\infty}\le\norm{f}_{L^2}^{1/2}\norm{f'}_{L^2}^{1/2}$. Hence
\[
\norm{f'}_{L^2}\le C\norm{\sw'}_{L^2}(1+\norm{f}_{L^\infty})\le C\norm{\sw'}_{L^2}\bigl(1+\norm{f}_{L^2}^{1/2}\norm{f'}_{L^2}^{1/2}\bigr).
\]
Write $X=\norm{f'}_{L^2}$ and $A=C\norm{\sw'}_{L^2}$, and recall $\norm{f}_{L^2}\le C$. The last display reads $X\le A+AC X^{1/2}$, and $AC X^{1/2}\le\frac12X+\frac12C^2A^2$, so $X\le2A+C^2A^2$. This implies $\norm{f'}_{L^2}\le C(1+\norm{\sw'}_{L^2})^2$. For $\abs{y}\le1$, $\norm{\sw'}_{L^2}\le C(1+t)^2$ by Lemma~\ref{lem:rprime}. This gives the power $4$ for $f$, and then for $m_\pm-I=f\,(I\pm\sw_\pm)\pm\sw_\pm$.
\end{proof}

\begin{proposition}\label{prop:conv}
$\norm{\partial_t\rho_t}_{\Hoo}\le C(1+t)^6\Gamma(t)$. If $\alpha>7$, then $\rho_t\to\rho_\infty$ in $\Hoo$ with $\norm{\rho_t-\rho_\infty}_{\Hoo}\le C\int_t^\infty(1+s)^6\Gamma(s)ds$; $\sup\abs{\rho_\infty}\le1-\varepsilon_0$, and $\cS^{-1}\rho_\infty$ is odd in $x$.
\end{proposition}
\begin{proof}
\emph{Formula for $\partial_t\rho_t$.}\enspace Let $\tilde\chi\sim(1,0)^Te^{-ikx}$ as $x\to+\infty$, so that $\varphi=a\tilde\chi+b\chi$. Varying $q$ gives $\delta a=\int\det(\delta Q\varphi,\chi)\dd y$ and $\delta b=\int\det(\tilde\chi,\delta Q\varphi)\dd y$, hence $\delta r=(a\,\delta b-b\,\delta a)/a^2=\int a^{-2}\det(\varphi,\delta Q\varphi)\dd y$, that is,
\begin{equation}\label{eq:dr}
\delta r=\int a^{-2}(\varphi_1^2\,\delta\bar q-\varphi_2^2\,\delta q)\dd y.
\end{equation}
Let $n=\varphi e^{iky}/a$, the first column of $m_+$, so $n_1-1$ and $n_2$ are controlled by Lemma~\ref{lem:rh}. By Lemma~\ref{lem:time}, for each real $k$,
\begin{equation}\label{eq:F}
\partial_t\rho_t=e^{-4ik^2t}F,\qquad F(k)=i\int_{-1}^1e^{-2iky}\bigl(\Gob\,n_1^2+\Go\,n_2^2\bigr)dy.
\end{equation}
The $\Hoo$ norm in $k$ has three parts: $\norm{\cdot}_{L^2}$, $\norm{\partial_k\cdot}_{L^2}$ and $\norm{k\,\cdot}_{L^2}$.
\step{$L^2$ and $\partial_k$.} Write $f_1=n_1-1$, $f_2=n_2$, so $n_1^2=1+2f_1+f_1^2$. The term $1$ gives a Fourier transform of $\Gob$, which has compact support. For the others use $\norm{f}_{L^\infty}\le C(1+t)^2$ and $\norm{f}_{H^1}\le C(1+t)^4$. The worst term is $f_1\partial_kf_1$, of size $(1+t)^{2+4}$. This gives $\norm{F}_{H^1}\le C(1+t)^6\Gamma$.
\step{Weight $k$.} A factor $k$ can be traded for a $y$-derivative. From $n_1'=qn_2$ and $n_2'=2ikn_2+\bar qn_1$ (primes in $y$),
\begin{align*}
2ik\,e^{-2iky}n_1^2&=-\partial_y\bigl(e^{-2iky}n_1^2\bigr)+2q\,e^{-2iky}n_1n_2,\\
2ik\,e^{-2iky}n_2^2&=\phantom{-}\partial_y\bigl(e^{-2iky}n_2^2\bigr)-2\bar q\,e^{-2iky}n_1n_2.
\end{align*}
Integrate by parts in $y$. This is where $\Go\in H^1$, that is $G(0,t)=0$, is used, and it is the reason for the second term of the lift $w$. So $\norm{kF}_{L^2}\le C(1+t)^2\Gamma$. The phase in \eqref{eq:F} contributes $8t\norm{kF}_{L^2}\le C(1+t)^3\Gamma$ to $\norm{\partial_k\partial_t\rho_t}_{L^2}$.
\step{Integration.} By Lemma~\ref{lem:time}, $\rho_T(k)-\rho_s(k)=\int_s^T\partial_t\rho_t(k)\dd t$ for every real $k$. By Minkowski's inequality the $\Hoo$ norm of the left side is at most $C\int_s^T(1+t)^6\Gamma\dd t$, which is finite as $T\to\infty$ when $\alpha>7$. So $\rho_t$ is Cauchy in $\Hoo\subset L^\infty$, and the sup bound passes to the limit.
\step{Oddness of the limit solution.} $\rho_t=\cS(\Phi_{-t}V(t))$, and $\Phi_{-t}V(t)$ is odd in $x$ because $V(t)$ is and the flow preserves oddness. As $\cS^{-1}$ is continuous, $\cS^{-1}\rho_\infty=\lim_{t\to\infty}\Phi_{-t}V(t)$ in $\Hoo$, which is odd.
\end{proof}
\begin{inwords}
The last step also says what $U$ is. Take the solution at a late time $t$, run it \emph{backwards} to time $0$ as if there were no wall, and let $t\to\infty$. The limit is the initial state of $U$.
\end{inwords}

\begin{remark}[The linearizable problem]\label{rem:linearizable}
In the language of the unified transform \cite{Fokas97,FIS05}, the boundary condition $u(0,t)=0$ is \emph{linearizable}: the half-line problem with this condition needs no unknown boundary value, because its solution is the right half of an odd solution on the full line, and the full-line transform solves it. This problem enters the paper here, through the limit $\rho_\infty$. The function $U(t)=\Phi_t(\cS^{-1}\rho_\infty)$ is odd. To repeat the reason: it is a limit of odd functions, evolved by a flow that keeps odd functions odd. In detail,
\begin{itemize}
\item $V(t)$ is odd for every $t$, being an odd extension;
\item the full-line flow preserves oddness: if $q(x,t)$ solves the equation, so does $-q(-x,t)$, and by uniqueness an odd initial value stays odd; hence $\Phi_{-t}V(t)$ is odd;
\item $\rho_t$ is the reflection coefficient of $\Phi_{-t}V(t)$ and $\rho_t\to\rho_\infty$ in $\Hoo$; as $\cS^{-1}$ is continuous, $\Phi_{-t}V(t)\to\cS^{-1}\rho_\infty$ in $\Hoo$, and a limit of odd functions is odd;
\item applying $\Phi_t$ to the odd function $\cS^{-1}\rho_\infty$ keeps it odd.
\end{itemize}
So $U(0,t)=0$, and its restriction to $x\ge0$ solves the linearizable problem with initial value $\cS^{-1}\rho_\infty$. Theorems~\ref{thm:exp} and~\ref{thm:alg} thus say that the solution with decaying Dirichlet data approaches a solution of the linearizable problem.

The spectral data of $U$ are $\rho_\infty$ and $a_\infty:=a(\,\cdot\,;\cS^{-1}\rho_\infty)$. The coefficient $a_t$ converges as well: $a(k;\cdot)$ is continuous on $L^1\supset\Hoo$, uniformly in $k\in\R$, and it is invariant under $\Phi_t$, so
\[
a_t=a\bigl(\,\cdot\,;\Phi_{-t}V(t)\bigr)\to a_\infty\qquad(t\to\infty).
\]
On the real axis $\abs{a_\infty}^{-2}=1-\abs{\rho_\infty}^2$, so $a_\infty$ carries no information beyond $\abs{\rho_\infty}$; this is why the proof works with $\rho_\infty$ alone. By the symmetry relations of Section~\ref{sec:scattering},
\[
a_\infty(-k)=\overline{a_\infty(k)},\qquad\rho_\infty(-k)=-\rho_\infty(k)\,a_\infty(k)/\overline{a_\infty(k)},\qquad\rho_\infty(0)=0\qquad(k\in\R),
\]
which is the spectral form of the condition $U(0,t)=0$. The same relations hold for $a_t$ and $\rho_t$ at every finite time, because $V(t)$ is odd. So the forced problem \eqref{eq:forced} has the symmetry of the linearizable problem throughout, and the wall acts only through the force $\Go$, which moves $\rho_t$ within this class.
\end{remark}

\section{Proofs of the theorems}\label{sec:proofs}
\subsection{Proof of Theorem \ref{thm:alg} and Corollary \ref{cor:dz}}
By Proposition~\ref{prop:conv} and the bijectivity of $\cS$ \cite{Zhou98,DZ03}, $\rho_\infty$ is the reflection coefficient of an odd $U(\cdot,0)\in\Hoo$. At time $t$, $V$ and $U$ have reflection coefficients $e^{4ik^2t}\rho_t$ and $e^{4ik^2t}\rho_\infty$. These are close, and it remains to show that the inverse transform preserves closeness, uniformly in $x$.

Let $m^{(1)},m^{(2)}$ be the corresponding Riemann--Hilbert solutions at $(x,t)$, with jumps $\sv_1,\sv_2$. Their quotient $N=m^{(1)}(m^{(2)})^{-1}$ tends to $I$ at infinity and has the jump
\[
N_+-N_-=J:=m_-^{(1)}(\sv_1-\sv_2)(m_+^{(2)})^{-1}.
\]
\step{Bounds.} The first part of Lemma~\ref{lem:rh} holds for all $x$ and depends only on $\varepsilon_0$ and the $L^2$ norm of the reflection coefficient. So both $m^{(j)}_\pm-I$ are bounded in $L^2_k$ uniformly in $(x,t)$. The same holds for the inverses: because $\det m^{(j)}=1$, the entries of $(m^{(j)})^{-1}$ are, up to sign and order, those of $m^{(j)}$. Also $\abs{\sv_1-\sv_2}\le C\abs{\rho_t-\rho_\infty}$, since the oscillating factors are common to both. Expand the product $J$: $\sv_1-\sv_2$ is multiplied by $1$, by one $L^2$ function, or by a product of two. Therefore
\begin{equation}\label{eq:J}
\norm{J}_{L^1_k}\le C\norm{\rho_t-\rho_\infty}_{L^1\cap L^2\cap L^\infty}\le C\norm{\rho_t-\rho_\infty}_{\Hoo},
\end{equation}
uniformly in $x$; the last step uses $\norm{\rho}_{L^1}\le C(\norm{\rho}_{L^2}+\norm{k\rho}_{L^2})$.
\step{The difference of the solutions.} The boundary values of $N-I$ lie in $L^1+L^2$, and $N-I$ is the Cauchy integral of its jump, by the product rule for Cauchy integrals \cite[(2.13)--(2.15)]{DZ03} applied to $N-I=(m^{(1)}-I)((m^{(2)})^{-1}-I)+(m^{(1)}-I)+((m^{(2)})^{-1}-I)$:
\[
N(k)-I=\frac1{2\pi i}\int_\R\frac{J(s)}{s-k}\dd s.
\]
Let $k=i\tau$, $\tau\to\infty$. Since $\abs{k/(s-k)}\le1$ there and $J\in L^1$, dominated convergence gives $k(N(k)-I)\to-\frac1{2\pi i}\int_\R J\dd s$. The limit is also the difference of the $1/k$ coefficients of $m^{(1)}$ and $m^{(2)}$, which exist by \cite[(3.18)]{DZ03}. As $q=2i(m^{[1]})_{12}$, we get the exact identity
\[
V(x,t)-U(x,t)=-\frac1\pi\int_\R\bigl[m_-^{(1)}(\sv_1-\sv_2)(m_+^{(2)})^{-1}\bigr]_{12}dk.
\]
With \eqref{eq:J},
\[
\sup_{x\in\R}\abs{V-U}\le C\norm{\rho_t-\rho_\infty}_{\Hoo}.
\]
On $x\ge0$, $u=V+w$ with $\abs{w}\le C\Gamma$. With the rate in Proposition~\ref{prop:conv}, this proves the theorem.

For the corollary, $\Gamma=O(t^{-\alpha})$ gives $\sup_{x\ge0}\abs{u-U}=O(t^{7-\alpha})$, and $7-\alpha<-\frac12$ when $\alpha>\frac{15}2$. The statement follows from \cite[Theorem 1.1]{DZ03} for $U$, whose error is uniform in $x\in\R$.\hfill\qedsymbol

\subsection{Proof of Theorem \ref{thm:exp}}
\begin{proof}
Let $g_0\in\mathcal D_\gamma$. Then $\Gamma\le Ce^{-\gamma t}$, so Theorem~\ref{thm:alg} applies. For these data its proof is shorter than in general: the uniform bound on $a_t$ is given by Corollary~\ref{cor:direct}, so the off-axis argument of Section~\ref{sec:uniform} (Lemmas~\ref{lem:offaxis} and~\ref{lem:spikes}, Proposition~\ref{prop:uniform}) can be skipped. For $\gamma'<\gamma$
\[
\sup_{x\ge0}\abs{u-U}\le C\Bigl(e^{-\gamma t}+\int_t^\infty(1+s)^6e^{-\gamma s}ds\Bigr)\le C'e^{-\gamma't}.
\]
The asymptotics follow from Corollary~\ref{cor:dz}.
\step{Continuity of $g_0\mapsto\rho_\infty$.} Let $B$ be a small ball in $\mathcal D_\gamma$. The constants in Lemma~\ref{lem:apriori} are uniform on $B$. So are those in Lemmas~\ref{lem:offaxis} and \ref{lem:spikes}, and $\sup_{t\le T_0}\norm{V(t)}_{L^1}$ is bounded on $B$ for each $T_0$; hence $\varepsilon_0$ in Proposition~\ref{prop:uniform} can be chosen uniformly on $B$. (Alternatively, the constants $C_1$, $C_2$ and $I$ of Corollary~\ref{cor:direct} are bounded on $B$.) The constants in Section~\ref{sec:convergence} depend only on these, so
\[
\sup_{g_0\in B}\norm{\rho_T-\rho_\infty}_{\Hoo}\le C_B\int_T^\infty(1+s)^6e^{-\gamma s}ds\to0\qquad(T\to\infty).
\]
For fixed $T$, $g_0\mapsto V(T)\in\Hoo$ is continuous by Lemma~\ref{lem:wp}, and $\cS$ is continuous on $\Hoo$, so $g_0\mapsto\rho_T$ is continuous. A locally uniform limit of continuous maps is continuous.
\step{Continuity of the coefficients.} The modulus of the Deift--Zhou amplitude is a continuous function of $\abs{\rho_\infty(k)}<1$. Its phase, where $\rho_\infty(k)\ne0$, involves $\arg\rho_\infty(k)$, a Gamma function of $\log(1-\abs{\rho_\infty(k)}^2)$, and an integral of $\log\abs{s-k}$ against $d\log(1-\abs{\rho_\infty(s)}^2)$ over a half-line. The density of this measure is $-2\re(\bar\rho_\infty\rho_\infty')/(1-\abs{\rho_\infty}^2)$. As $\rho_\infty$ is bounded and $\rho_\infty',s\rho_\infty\in L^2$, the integral converges absolutely and depends continuously on $\rho_\infty\in\Hoo$, locally uniformly in $k$. No bound on $u_x(0,t)$ was assumed: the only one used, $u_x(0,\cdot)\in L^2$, is derived in Lemma~\ref{lem:apriori}.
\end{proof}

\section*{Acknowledgements}
Claude, an AI system developed by Anthropic, helped with the
proofs in this paper, including their checking, and with the
presentation. The authors take responsibility for the content. AC
is supported by JST [Moonshot R\&D][Grant Number JPMJMS25A5].

\appendix
\section{Notation}\label{app:notation}
\begin{center}
\begin{tabular}{@{}l>{\raggedright\arraybackslash}p{0.74\textwidth}@{}}
\toprule
Symbol & Meaning\\\midrule
$u$, $g_0$, $g_1$ & half-line solution; prescribed value $u(0,t)$; unknown Neumann trace $u_x(0,t)$\\
$\Gamma(t)$ & $\abs{g_0}+\abs{g_0'}+\abs{g_0''}$, the strength of the wall at time $t$\\
$\alpha$ & decay exponent, $\Gamma=O(t^{-\alpha})$\\
$w$, $v=u-w$ & explicit correction supported in $0\le x\le1$; remainder with $v(0,t)=0$\\
$V$, $\Go$ & odd extension of $v$ to $\R$; the force that replaces the wall, supported in $[-1,1]$\\
$U$ & the odd full-line solution that $u$ approaches\\
$\Hoo$ & functions with $f,f',xf\in L^2(\R)$ (or $f,f',kf$ when the variable is $k$)\\
$\Phi_t$, $\cS$ & full-line flow; scattering map $q\mapsto r$\\
$k$, $\kappa$ & spectral parameter (frequency); its imaginary part. In Corollary~\ref{cor:dz} and \eqref{eq:dz}, $\kappa$ is instead the gain in the error exponent\\
$\varphi$, $\chi$ & Jost solutions, normalised at $-\infty$ and at $+\infty$\\
$a_t$, $b_t$, $r_t=b_t/a_t$ & scattering data of $V(t)$ (not of the odd extension of $u$); $1-\abs{r_t}^2=\abs{a_t}^{-2}$\\
$\rho_t$, $\rho_\infty$ & profile $e^{-4ik^2t}r_t$, constant without forcing; its limit\\
$Y(T)$ & $\sup_{k\in\R}\log\abs{a_T(k)}$\\
$S$, $S_R$ & scattering matrix; that of $V$ cut off to $[-R,R]$\\
$m_\pm$, $\sv$ & boundary values of the Riemann--Hilbert solution; its jump matrix\\
$n$ & $\varphi e^{iky}/a$, the first column of $m_+$\\
$\varepsilon_0$ & gap in $\sup\abs{r_t}\le1-\varepsilon_0$\\
$\norm{\cdot}_{L^p}$, $\norm{\cdot}_{H^s}$ & usual Lebesgue and Sobolev norms\\\bottomrule
\end{tabular}
\end{center}

\section{Standard facts used}\label{app:facts}
\begin{itemize}
\item \emph{Bernstein's inequality} \cite{Boas54}. If $f$ is entire of exponential type at most $\sigma$ (roughly, its Fourier transform lives in $[-\sigma,\sigma]$) and $f\in L^p(\R)$, then $\norm{f'}_{L^p}\le\sigma\norm{f}_{L^p}$. We use $p=2$ and $p=\infty$. A function made of bounded frequencies cannot change quickly. Appendix~\ref{app:bernstein} gives the precise statement, the reason behind it, and the check that $a_R$ and $b_R$ satisfy its hypotheses.
\item \emph{Riemann--Lebesgue lemma.} The Fourier transform of an integrable function is continuous and tends to zero at infinity.
\item \emph{Fatou's lemma.} If $f_n\ge0$ and $f_n\to f$ pointwise, then $\int f\le\liminf\int f_n$.
\item \emph{Poisson integral.} A bounded harmonic function in the upper half-plane that is continuous up to $\R$ is, at each point, a weighted average of its boundary values. At height $\kappa$ above $k_*$, most of the weight sits within a few multiples of $\kappa$ of $k_*$. In particular it never exceeds its supremum on $\R$ (maximum principle).
\item \emph{Plancherel's identity.} $\int\abs{\int f(x)e^{2ikx}dx}^2dk=\pi\int\abs{f}^2dx$.
\item \emph{Minkowski's integral inequality.} The norm of an integral is at most the integral of the norms.
\item \emph{Duhamel's formula.} The solution of a forced equation is the free solution plus the accumulated free evolution of the force.
\item \emph{Gronwall's inequality.} If a quantity grows at most at a rate proportional to itself plus a source, it is at most exponential in time.
\item \emph{Cauchy projections.} Every $f\in L^2(\R)$ is uniquely $f_+-f_-$, where $f_\pm=C^\pm f$ extend analytically to the upper and lower half-planes. The operators $C^\pm$ have norm $1$ on $L^2$.
\end{itemize}

\section{A note on Bernstein's inequality}\label{app:bernstein}
Bernstein's inequality is used twice: in Lemma~\ref{lem:spikes} for $b_R$ in $L^\infty$, and in Lemma~\ref{lem:rprime} for $b_R$ in $L^2$ and $a_R$ in $L^\infty$. Since the uniform bound of Section~\ref{sec:uniform} rests on it, we state it precisely and check its hypotheses.

\paragraph{Statement.} An entire function $f$ is of \emph{exponential type at most $\sigma$} if for every $\eta>0$ there is $C_\eta$ with $\abs{f(z)}\le C_\eta e^{(\sigma+\eta)\abs z}$ for all $z\in\C$.

\begin{theorem}[Bernstein; see {\cite[Chapter 11]{Boas54}}]\label{thm:bernstein}
Let $f$ be entire of exponential type at most $\sigma$.
\begin{enumerate}[label=\textup{(\alph*)}]
\item If $f$ is bounded on $\R$, then $\sup_\R\abs{f'}\le\sigma\sup_\R\abs f$.
\item If $f\in L^p(\R)$ for some $1\le p<\infty$, then $\norm{f'}_{L^p(\R)}\le\sigma\norm f_{L^p(\R)}$.
\end{enumerate}
\end{theorem}
Two features matter for us. The constant is the type $\sigma$ alone: it does not depend on how large $f$ is, on the real axis or off it. And the hypothesis has two parts, growth of at most exponential type in the complex plane \emph{and} boundedness (or integrability) on the real axis. The first part cannot be dropped: $\sin(z^2)$ is bounded on $\R$, but it is not of exponential type, and its derivative is unbounded on $\R$. So the type has to be established in the whole complex plane; it cannot be read off from the real axis.

\paragraph{Why it is true.} For $f$ as in (a) there is an exact formula, due to M.~Riesz, that expresses the derivative through translates of $f$ \cite[Chapter 11]{Boas54}:
\[
f'(x)=\frac{4\sigma}{\pi^2}\sum_{j\in\mathbb Z}\frac{(-1)^j}{(2j+1)^2}\,f\Bigl(x+\frac{(2j+1)\pi}{2\sigma}\Bigr).
\]
Since $\sum_{j\in\mathbb Z}(2j+1)^{-2}=\pi^2/4$, the moduli of the coefficients sum to exactly $\sigma$. So $f'$ is $\sigma$ times a signed average of translates of $f$, and (a) follows at once. The same argument gives (b), and indeed the inequality in every translation-invariant norm; a function as in (b) is automatically bounded on $\R$, so the formula applies to it. For $p=2$ there is also a one-line proof: by the Paley--Wiener theorem the Fourier transform of $f$ is supported in $[-\sigma,\sigma]$, and Plancherel's identity gives (b). We do not reprove the formula here.

\paragraph{Sharpness, and what it says about spikes.} For $f(x)=\sin\sigma x$ both sides of (a) equal $\sigma$, so the constant cannot be improved. In the form in which we use it, (a) says: if $\abs f$ attains its maximum over $\R$ at $x_*$, then
\[
\abs{f(x)}\ge\bigl(1-\sigma\abs{x-x_*}\bigr)\abs{f(x_*)}\qquad(x\in\R).
\]
A peak of a function of type $\sigma$ therefore has width at least of order $1/\sigma$, whatever its height. This is Step~2 of Lemma~\ref{lem:spikes}, with $\sigma=2R$ and $\abs{x-x_*}\le\delta=T^{-\eps}/R$.

\paragraph{The hypotheses hold for $a_R$ and $b_R$.} Let $q\in L^1(\R)$ vanish outside $[-R,R]$, with $\ell=\norm q_{L^1}$, and consider one term $S_n$ of the series \eqref{eq:series}. Its integrand is a product of $n$ factors $q$ or $\bar q$ times $e^{\pm2iks}$, where
\[
s=x_1-x_2+x_3-\dots\pm x_n,\qquad R\ge x_1>x_2>\dots>x_n\ge-R.
\]
\begin{itemize}
\item \emph{$n$ odd} (entries $b_R$, $\overline{b_R}$). Grouping as $s=x_1-(x_2-x_3)-\dots-(x_{n-1}-x_n)$ shows $s\le x_1$, and grouping as $s=(x_1-x_2)+\dots+(x_{n-2}-x_{n-1})+x_n$ shows $s\ge x_n$. So $s\in[-R,R]$.
\item \emph{$n$ even} (entries $a_R$, $\overline{a_R}$). Now $s=(x_1-x_2)+\dots+(x_{n-1}-x_n)$, a sum of positive terms that is at most $x_1-x_n$. So $s\in[0,2R]$.
\end{itemize}
Each term therefore extends to an entire function of $k$, and for complex $k$ it is at most $(\ell^n/n!)\,e^{2R\abs{\im k}}$ in modulus for $n$ odd and $(\ell^n/n!)\,e^{4R\abs{\im k}}$ for $n$ even. The series converges uniformly on compact sets, so its sums are entire, and
\[
\abs{b_R(k)}\le\sinh(\ell)\,e^{2R\abs{\im k}},\qquad\abs{a_R(k)}\le\cosh(\ell)\,e^{4R\abs{\im k}}\qquad(k\in\C).
\]
Hence $b_R$ is of exponential type at most $2R$ and $a_R$ of type at most $4R$, and both are bounded on $\R$. So Theorem~\ref{thm:bernstein}(a) applies to both, and gives $\norm{b_R'}_\infty\le2R\norm{b_R}_\infty$ and $\norm{a_R'}_\infty\le4R\norm{a_R}_\infty$. In Lemma~\ref{lem:rprime}, $b_R\in L^2(\R)$ is shown there, so (b) with $p=2$ gives $\norm{b_R'}_{L^2}\le2R\norm{b_R}_{L^2}$.

\paragraph{Why this fits the problem.} The bounds just given contain $\sinh\ell$ and $\cosh\ell$, and in our application $\ell=\norm{V\one_{[-R,R]}}_{L^1}$ may grow with $t$. This is the exponential loss described in Section~\ref{sec:idea}. It does no harm here, because these bounds are used only \emph{qualitatively}, to verify the hypotheses. The constant in the conclusion is the type, $2R$ or $4R$, and the type depends only on where $V\one_{[-R,R]}$ is supported, not on its size. That is why the truncation radius $R$, a power of $t$, is the only quantity that enters Lemma~\ref{lem:spikes}.


\begin{thebibliography}{9}
\bibitem{AK15} D. C. Antonopoulou and S. Kamvissis, On the Dirichlet to Neumann problem for the 1-dimensional cubic NLS equation on the half-line, \emph{Nonlinearity} \textbf{28} (2015), 3073--3099; Addendum, \emph{Nonlinearity} \textbf{29} (2016), 3206--3214.
\bibitem{BC84} R. Beals and R. R. Coifman, Scattering and inverse scattering for first order systems, \emph{Comm. Pure Appl. Math.} \textbf{37} (1984), 39--90.
\bibitem{Boas54} R. P. Boas, \emph{Entire Functions}, Academic Press, New York, 1954.
\bibitem{DZ93} P. Deift and X. Zhou, A steepest descent method for oscillatory Riemann--Hilbert problems. Asymptotics for the MKdV equation, \emph{Ann. of Math.} \textbf{137} (1993), 295--368.
\bibitem{DZ03} P. Deift and X. Zhou, Long-time asymptotics for solutions of the NLS equation with initial data in a weighted Sobolev space, \emph{Comm. Pure Appl. Math.} \textbf{56} (2003), 1029--1077.
\bibitem{FT87} L. D. Faddeev and L. A. Takhtajan, \emph{Hamiltonian Methods in the Theory of Solitons}, Springer, Berlin, 1987.
\bibitem{Fokas97} A. S. Fokas, A unified transform method for solving linear and certain nonlinear PDEs, \emph{Proc. R. Soc. Lond. A} \textbf{453} (1997), 1411--1443.
\bibitem{FIS05} A. S. Fokas, A. R. Its and L.-Y. Sung, The nonlinear Schr\"odinger equation on the half-line, \emph{Nonlinearity} \textbf{18} (2005), 1771--1822.
\bibitem{Zhou98} X. Zhou, $L^2$-Sobolev space bijectivity of the scattering and inverse scattering transforms, \emph{Comm. Pure Appl. Math.} \textbf{51} (1998), 697--731.
\end{thebibliography}
\end{document}